\documentclass[11pt,a4paper]{article}
\usepackage[T1]{fontenc}
\usepackage[utf8]{inputenc}
\usepackage{lmodern}
\usepackage[margin=25mm]{geometry}
\usepackage{amsmath,amssymb,amsthm,booktabs,graphicx}
\usepackage[hidelinks]{hyperref}
\newtheorem{theorem}{Theorem}[section]
\newtheorem{lemma}[theorem]{Lemma}
\newtheorem{proposition}[theorem]{Proposition}
\newtheorem{corollary}[theorem]{Corollary}
\newtheorem{mainthm}{Theorem}

\theoremstyle{remark}
\newtheorem{remark}[theorem]{Remark}
\numberwithin{equation}{section}
\newcommand{\C}{\mathbb C}\newcommand{\Z}{\mathbb Z}\newcommand{\Q}{\mathbb Q}
\newcommand{\HH}{\mathbb H}\newcommand{\oC}{\widehat{\mathbb C}}
\newcommand{\cD}{\mathcal D}\newcommand{\cR}{\mathcal R}
\DeclareMathOperator{\tr}{tr}\DeclareMathOperator{\re}{Re}\DeclareMathOperator{\im}{Im}
\DeclareMathOperator{\arccosh}{arccosh}\DeclareMathOperator{\ax}{ax}
\newcommand{\Si}{\Sigma}\newcommand{\dinf}{\delta_\infty}
\newcommand{\zs}{z_*}
\title{The axial distance spectrum in Kleinian groups}
\author{G.\,J. Martin}
\date{Draft of 28 December 2026}

\begin{document}
\maketitle

\begin{abstract}
The hyperbolic distances between the axes of elliptic elements of orders $p$ and $q$ which generate a discrete
subgroup of $\mathrm{Isom}^+(\HH^3)$ form a spectrum
$0<\delta_1(p,q)<\delta_2(p,q)<\dots<\dinf(p,q)$ which is discrete below $\dinf(p,q)$ and continuous above it. Thus
$\dinf(p,q)$ is the least distance between the axes of generators of a discrete free product $\Z_p*\Z_q$. We prove
that for all $3\le p,q\le\infty$
\[ 3+\sin\tfrac\pi p\sin\tfrac\pi q\ \le\ 4\sin\tfrac\pi p\sin\tfrac\pi q\,\cosh\dinf(p,q)\ \le\ 4 , \]
so that a discrete group whose generators have closer axes than the lower bound allows is never a free product. 
The value $\dinf(p,q)$ is realised by a free product, and groups realising $\dinf(p,q)$ are geometrically infinite. For two parabolic generators
$z\mapsto z+1$ and $z\mapsto z/(\alpha z+1)$, where the role of the distance is played by $\log|\cdot |$, the distance between
canonical horoballs, we determine the extremal group exactly: $|\alpha|=1.5514300108\ldots$, the extremal group lies on
the boundary of the Riley slice at the point whose ending lamination has slope $\sqrt2-1=[0,2,2,2\ldots]$, and it is the limit of
infinitely many discrete groups which are not free and lie strictly inside the extremal circle. So the discrete part
of the spectrum is infinite in this case. A number of the proofs are computer assisted, with interval arithmetic.
\end{abstract}

\section{Introduction}\label{sec:intro}

A Kleinian group is a discrete subgroup of $\mathrm{Isom}^+(\HH^3)\cong PSL(2,\C)$ with no abelian subgroup of finite
index. An elliptic element $f$ fixes pointwise a hyperbolic line, its axis $\ax(f)$, and the axes of the
elliptic elements of a Kleinian group $\Gamma$ project to the singular set of the orbifold $\HH^3/\Gamma$. How close
two such axes can be is the subject of \emph{collaring theorems}: lower bounds for the distance give embedded
tubular neighbourhoods of the singular set and from these lower bounds for volume. Bounds of this kind were the main
tool in the identification of the hyperbolic $3$-orbifolds of smallest volume \cite{GMannals,MMannals} and have many other important geometric uses.

For elliptic $f$ and $g$ write $\delta(f,g)$ for the distance between their axes. If $f$ and $g$ have orders $p$ and
$q$ and $\delta(f,g)$ is large, then $\langle f,g\rangle$ is discrete and is the free product of the two cyclic
groups; the sharp condition is \cite{GMM}
\begin{equation}\label{eq:GMM}
 \cosh\delta(f,g)\ \ge\ \frac{1+\cos\frac\pi p\cos\frac\pi q}{\sin\frac\pi p\sin\frac\pi q},
\end{equation}
with equality in the $(p,q,\infty)$ triangle group. At the other end, the least positive distance $\delta_1(p,q)$
between axes of elliptics of orders $p$ and $q$ in any discrete group is known \cite{GMProc,GM1,GMM2}; it is
recalled in Theorem~\ref{thm:delta1} below. Between these two there is a set of possible distances with the structure of a
spectrum. Following \cite{M20}, for $p,q\ge2$ not both $2$ put $\delta_0(p,q)=0$ and
\begin{align*}
 \delta_n(p,q)&=\inf\{\delta(f,g):\ \langle f,g\rangle \text{ discrete},\ \delta(f,g)>\delta_{n-1}(p,q)\},\qquad n\ge1,\\
 \dinf(p,q)&=\inf\{\delta(f,g):\ \langle f,g\rangle \text{ discrete and equal to the free product }\langle f\rangle*\langle g\rangle\},
\end{align*}
where $f$ and $g$ run over primitive elliptics of orders $p$ and $q$ (rotations through $2\pi/p$ and $2\pi/q$).
The number $\dinf(p,q)$ is the threshold of freeness, it has the following property:
\emph{if $\langle f,g\rangle$ is discrete and $\delta(f,g)<\dinf(p,q)$, then there is a relation between $f$ and $g$
other than $f^p=g^q=1$.} It is also where the spectrum becomes continuous.

\begin{mainthm}[structure of the spectrum]\label{thm:A}
Let $p,q\ge2$, not both $2$.
\begin{enumerate}
\item Each $\delta_n(p,q)$, $1\le n<\infty$, is attained in a discrete group which is not the free product of
$\langle f\rangle$ and $\langle g\rangle$, and $\dinf(p,q)$ is attained in a discrete free product.
\item For every $\delta<\dinf(p,q)$ only finitely many conjugacy classes of discrete groups are generated by
elliptics of orders $p$ and $q$ whose axes are at positive distance at most $\delta$. In particular
$\delta_n(p,q)<\delta_{n+1}(p,q)\le\dinf(p,q)$ for as long as the $\delta_n$ are defined, and they can accumulate only at $\dinf(p,q)$.
\item Every $\delta\ge\dinf(p,q)$ is the distance between the axes of generators of a discrete free product, and for
$\delta>\dinf(p,q)$ of infinitely many discrete groups which are not conjugate.
\item If $\langle f,g\rangle$ is discrete and $\delta(f,g)>0$ there is an elliptic $\phi$ of order two with
$\langle f,\phi\rangle$ discrete and $0<\delta(f,\phi)\le\delta(f,g)$; hence $\delta_1(2,p)\le\delta_1(p,q)$. Moreover
$\dinf(2,p)=\tfrac12\dinf(p,p)$.
\end{enumerate}
\end{mainthm}

This is essentially \cite{M20}, which the present paper supersedes but does not rely on; the proof is in \S\ref{sec:structure}. The results
of \cite{M20} on $\dinf$ were upper bounds, found from roots of Farey polynomials. Here we prove lower bounds, which
is what a collaring theorem needs, and they turn out to be close to the truth.
To state them let
\[ L=L(p,q)=4\sin\tfrac\pi p\sin\tfrac\pi q ,\qquad \Si=L\cosh\delta . \]
In the normalisation of \S\ref{sec:prelim} the pair $(f,g)$ is determined up to conjugacy by a complex parameter $z$,
and $\Si=|z|+|z-L|$, so that the sets of constant axial distance are confocal ellipses in the $z$ plane. We write
$\Si_\infty(p,q)=L\cosh\dinf(p,q)$ and $\Si_1(p,q)=L\cosh\delta_1(p,q)$.

\begin{mainthm}[uniform bounds]\label{thm:B}
Let $3\le p,q\le\infty$ and let $\langle f,g\rangle$ be discrete and equal to the free product
$\langle f\rangle*\langle g\rangle$, with $f$, $g$ primitive elliptics of orders $p$, $q$, or parabolic
(order $\infty$, $\sin\frac\pi\infty=0$). Then
\begin{equation}\label{eq:B}
 \cosh\delta(f,g)\ \ge\ \frac14+\frac{3}{4\sin\frac\pi p\sin\frac\pi q},\qquad\text{that is}\qquad \Si_\infty(p,q)\ge3+\tfrac14L(p,q).
\end{equation}
(for a parabolic generator the first form is empty and the second reads as $|z|\ge\frac32$).
In the other direction $\Si_\infty(p,q)\le4(1+\cos\frac\pi p\cos\frac\pi q)$, and $\Si_\infty(p,q)\le4$ for two parabolics
and, granted that the cusp groups are discrete free products \cite{EMS3}, for all orders. The weaker inequality $\Si\ge3$ holds also for rotations which are not
primitive, in the form $|\gamma|+|\gamma+\frac14\beta(f)\beta(g)|\ge\frac92-\frac14\beta(f)\beta(g)$, where
$\gamma=\tr[f,g]-2$ and $\beta=\tr^2-4$.
\end{mainthm}

For orders $(3,3)$ this reads $\delta\ge\log2$, where the true value is $\dinf(3,3)=0.7165\ldots$ and
$\delta_1(3,3)=0.39\ldots$\,. The constant $3$ cannot be raised above $3.103$ (Theorem~\ref{thm:D}). For individual
pairs of orders we do better.

\begin{mainthm}[table]\label{thm:T}
For the $74$ pairs $(p,q)$ with $p,q\in\{3,\dots,10,12,20,\infty\}$ and the pairs $(p,p)$, $p\le16$ or
$p\in\{20,30,50,100\}$, one has $\Si_\infty(p,q)\ge T(p,q)$ with the values $T(p,q)$ of Tables~\ref{tab:eq} and~\ref{tab:ne}.
For instance
\[ \dinf(3,3)\ge0.7158,\quad\dinf(3,4)\ge0.9579,\quad\dinf(4,4)\ge1.1889,\quad\dinf(7,7)\ge2.1559 . \]
Every $T(p,q)$ is within $0.006$ of the numerical value of $\Si_\infty(p,q)$ where that is known. For $q\ge3$,
$\dinf(2,q)\ge\tfrac12\arccosh\bigl(T(q,q)/L(q,q)\bigr)$.
\end{mainthm}

Theorems~\ref{thm:B} and~\ref{thm:T} are computer assisted. The mathematical input is elementary (\S\ref{sec:lower}): in
a discrete free product, suitable pairs of conjugates of the generators again generate discrete free products, and
the parameters of those pairs are explicit polynomials in $z$ built from the Farey words of Keen and Series. A point
$z$ is excluded as soon as one of these polynomials maps it to a point which is already excluded. The computer
verifies, with rigorous enclosures, that finitely many boxes cover the inside of an ellipse and that on each box one
such strict inequality holds.

\begin{figure}[t]\centering
\includegraphics[width=\textwidth]{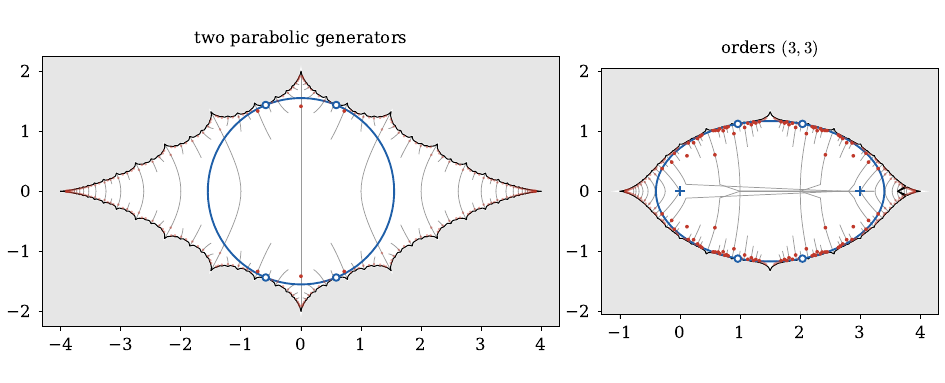}
\caption{Left: two parabolic generators. The complement of the Riley slice (white), the extended rays of the slopes
of denominator at most $13$ (grey), the index $2$ Heckoid groups of denominator at most $21$ (red), and the extremal
circle $|z|=|\zs|$ of Theorem~\ref{thm:D}, which touches the slice at the four marked points. Right: orders $(3,3)$,
with the extremal ellipse $|z|+|z-3|=3.8036$ of constant axial distance $\dinf(3,3)=0.7165$, its foci, and the
certified ellipse $|z|+|z-3|=3.802$ of Theorem~\ref{thm:T} (dashed, barely distinguishable from it). }\label{fig:slices}
\end{figure}

The set $\cD(p,q)$ of parameters of discrete free products is closed, and it is the closure of the open set
$\cR(p,q)$ of those groups whose quotient of the ordinary set is a sphere with four cone points of orders
$p,p,q,q$; for $p=q=\infty$ this is the Riley slice. The extremal ellipse $\Si=\Si_\infty$ is the largest of the
confocal ellipses whose interior misses $\cD(p,q)$ (Figure~\ref{fig:slices}), and where it touches is of some interest. In \cite{M20} we asked
whether the group there is a cusp group or geometrically infinite, and tied this to the question of whether the set
$\{\delta_n(p,q)\}$ is finite.

\begin{mainthm}[closest axes]\label{thm:C}
Let $3\le p\le q<\infty$. Every discrete free product $\langle f\rangle*\langle g\rangle$ of primitive elliptics of
orders $p$ and $q$ with $\delta(f,g)=\dinf(p,q)$ is geometrically infinite. So is the extremal group for two
parabolic generators.
\end{mainthm}

The reason is that the geometrically finite groups on $\partial\cR(p,q)$ are the cusp groups, and at a cusp the slice
has an outward pointing spike, at which no smooth curve bounding a region in the complement can touch. For finite
orders the proof (\S\ref{sec:infinite}) uses results of \cite{EMS2,EMS3} on these slices, and the theorem is also proved
in \cite{EMS3}.

The second part of the question has a surprising answer, which we can prove for two parabolics. Let
\[ X=\begin{pmatrix}1&1\\0&1\end{pmatrix},\qquad Y_z=\begin{pmatrix}1&0\\ z&1\end{pmatrix}. \]
Here $L=0$, the ellipses are the circles $|z|=\text{const}$, and $\log|z|$ is the signed distance between the horoballs
at the fixed points of $X$ and $Y_z$ on whose boundaries these elements translate by distance $1$ (\S\ref{sec:prelim}).
The classical bound is $|z|\ge1$ for every discrete group (Shimizu, Leutbecher), and $|z|\ge4$ suffices for
discreteness and freeness.

\begin{mainthm}[two parabolics: the extremal group]\label{thm:D}
If $\langle X,Y_z\rangle$ is discrete and free of rank two, then
\begin{align*} |z|\ \ge\ |\zs|&=1.55143001089784265\ldots,\\ \zs&=-0.58702189305755729\ldots+1.43608508654104543\ldots i, \end{align*}
with equality exactly for $z\in\{\pm\zs,\pm\overline{\zs}\}$. The point $\zs$ lies on the boundary of the Riley slice;
it is the limit of the cusps whose slopes are the convergents of $\sqrt2-1=[0;2,2,2,\dots]$.
\end{mainthm}

\begin{mainthm}[two parabolics: groups inside the extremal circle]\label{thm:E}
Let $c_k$ be the $k$-th convergent of $\sqrt2-1$. For every $k\ge30$ the Heckoid group $G(c_k;2)$, a discrete group
generated by two parabolics which is not free, has a parameter $e_k$ with $|e_k|<|\zs|$, and
\[ |e_k-\zs|=C_\pm\,(9+4\sqrt5)^{-k/2}\,(1+\epsilon_k),\qquad|\epsilon_k|\le0.07, \]
with $C_\pm>0$ depending only on the parity of $k$. Hence infinitely many discrete groups lie strictly inside the
extremal circle; they accumulate only at the four points of Theorem~\ref{thm:D}, and the values of $|z|$ at discrete
groups with $|z|<|\zs|$ form an infinite increasing sequence converging to $|\zs|$.
\end{mainthm}

\begin{figure}[t]\centering
\includegraphics[width=\textwidth]{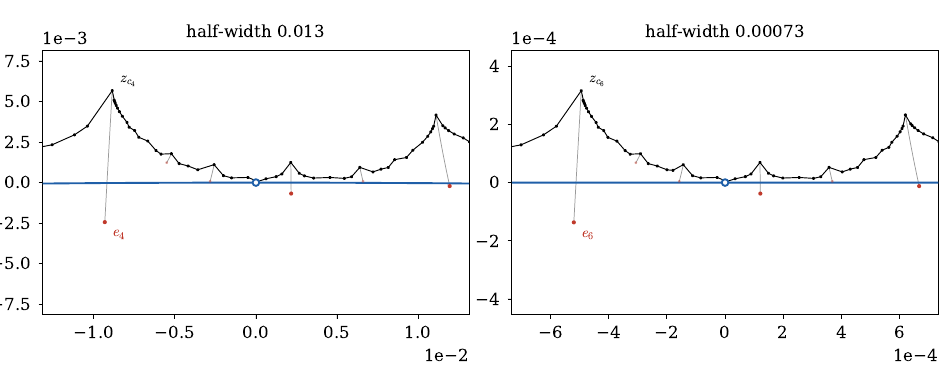}
\caption{The parameter plane near $\zs$ at two scales which differ by the factor $\Lambda=9+4\sqrt5$, in the
coordinate $w=i\,(z-\zs)\,|\zs|/\zs$, in which the outward normal of the extremal circle points upwards (numerical). Black: cusps, joined in the order of their slopes. Grey: the extended rays, from each cusp
to the index $2$ Heckoid group (red dots). Blue: the extremal circle $|z|=|\zs|$, which is tangent at $\zs$; the
discrete free groups lie on the upper side. The Heckoid groups of the convergents $c_k$ (labelled) lie below the
circle on alternate sides.}\label{fig:zoom}
\end{figure}

So the extremal group is geometrically infinite and the discrete part of the spectrum is infinite all the same. The
mechanism is a self-similarity of the Riley slice at $\zs$. The traces of the Farey words of the convergents $c_k$
are computed by iterating a polynomial automorphism $g$ of the surface $x^2+y^2+m^2=xym$; $g^2$ has a hyperbolic
fixed point $P_0=(2^{3/4}e^{i\pi/8},2^{3/4}e^{-i\pi/8},2e^{-i\pi/4})$ with multiplier $\Lambda=9+4\sqrt5$, and the line of
parameters crosses its stable manifold transversally at $\zs$. Near $\zs$ the parameter plane therefore looks, at
the scales $\Lambda^{-n}$, like the unstable manifold of $P_0$, and both the cusps and the Heckoid groups of the
convergents are placed along it; the Heckoid groups fall on the inner side of the tangent line, at angles
$72.7^\circ$ and $-75.3^\circ$ from the inward normal (\S\ref{sec:heckoid}, Figure~\ref{fig:zoom}). The fixed point and
multiplier are explicit for all equal orders (Proposition~\ref{prop:fix}): $\Lambda+\Lambda^{-1}=18+16\sin^2\frac\pi p$.
The same structure is visible numerically for every pair of orders, with a tangency slope which is $\sqrt2-1$ when
$p=q$ but depends on the pair in general, in steps (\S\ref{sec:orders}).

Finally the gap between the bottom of the spectrum and the start of its continuous part is surprisingly small, given both
tend to infinity with $\min\{p,q\}$.

\begin{corollary}[spectral gap]\label{cor:gap}
Among all $3\le p,q<\infty$ the gap $\dinf(p,q)-\delta_1(p,q)$ is largest for orders $(7,7)$, where it lies between
$1.065$ and $1.111$; for every other pair it is at most $1.014$. If $p\ne q$ tend to infinity, the upper and lower limits of the gap lie in $[\log\frac32,\log2]$.
\end{corollary}

For Fuchsian groups the corresponding gap is exactly $1.4059\ldots$, attained for orders $(3,7)$ \cite{M20}.

\paragraph{Standing of the proofs.} Theorem~\ref{thm:A} and the exclusion lemmas of \S\ref{sec:lower} are proved by hand.
Theorems~\ref{thm:B}, \ref{thm:T}, \ref{thm:D} and~\ref{thm:E} are computer assisted; \S\ref{sec:lower}, \S\ref{sec:tracemap}--\S\ref{sec:minimum}
state exactly what the programs verify, and \S\ref{sec:comp} records which checks were made independently. The lower
bound in Theorem~\ref{thm:D} uses, beyond the computation, only the Shimizu--Leutbecher inequality, the closedness of
$\cD$ and the combinatorics of Farey words. That the bound is attained, and Theorem~\ref{thm:E}, use in addition
the identification of the cusps by Keen and Series \cite{KS,KoS}, the Heckoid orbifolds of Lee and Sakuma
\cite{LS,A1}, Weiss's rigidity theorem for cone manifolds \cite{Weiss}, and a theorem on Farey polynomials from our
companion paper \cite{FS} (Theorem~\ref{thm:slit} below). Theorem~\ref{thm:C} for finite orders, the bound $\Si_\infty\le4$ for finite orders and the upper bounds of
\S\ref{sec:orders} (hence the upper bounds in Corollary~\ref{cor:gap}) depend on \cite{EMS2,EMS3}, which are not yet published; the upper bounds need only that the cusps are points of $\cD(p,q)$ \cite{EMS3}.
Numerical statements, which are not proved, are confined to \S\ref{sec:orders} and are marked as such.

\paragraph{Plan.} \S\ref{sec:prelim}: the parameter, the ellipses, Farey words. \S\ref{sec:structure}: Theorem~\ref{thm:A}.
\S\ref{sec:lower}: Theorems~\ref{thm:B} and~\ref{thm:T}. \S\ref{sec:infinite}: Theorem~\ref{thm:C}. \S\ref{sec:tracemap}--\S\ref{sec:minimum}: two
parabolics. \S\ref{sec:orders}: other orders, upper bounds, the gap. \S\ref{sec:comp}: the computations.

\section{The parameter, the ellipses and the Farey words}\label{sec:prelim}

\subsection{Normalisation and the axial distance}
For $A\in SL(2,\C)$ put $\beta(A)=\tr^2A-4$, and for a pair $\gamma(A,B)=\tr[A,B]-2$, $[A,B]=ABA^{-1}B^{-1}$, we call $\beta$ and $\gamma$ the trace parameters. A pair with
$\gamma(A,B)\ne0$ is determined up to conjugacy by $(\beta(A),\beta(B),\gamma(A,B))$ once the traces are chosen
\cite{GM1}; $\gamma(A,B)=0$ exactly when $A$ and $B$ have a common fixed point in $\oC$. If $A$ and $B$ are elliptic
or loxodromic and $\delta+i\theta$ is the complex distance between their axes ($\theta$ the angle between the planes
which the axes span with the common perpendicular), then \cite{GM1}
\begin{equation}\label{eq:gm}
 4\gamma(A,B)=\beta(A)\beta(B)\sinh^2(\delta+i\theta),\qquad
 \cosh2\delta=\Bigl|\frac{4\gamma}{\beta(A)\beta(B)}+1\Bigr|+\Bigl|\frac{4\gamma}{\beta(A)\beta(B)}\Bigr| .
\end{equation}
Throughout, $p,q\in\{2,3,\dots,\infty\}$ are the orders,
\[ \alpha=\frac\pi p,\qquad\beta=\frac\pi q,\qquad \mu_p=4\sin^2\alpha,\qquad L=L(p,q)=4\sin\alpha\sin\beta \]
($\alpha=0$ for a parabolic; $\beta$ with an argument always means $\tr^2-4$), and
\begin{equation}\label{eq:fg}
 f=\begin{pmatrix}e^{i\alpha}&1\\0&e^{-i\alpha}\end{pmatrix},\qquad g=g_z=\begin{pmatrix}e^{i\beta}&0\\z&e^{-i\beta}\end{pmatrix},\qquad z\in\C .
\end{equation}
Then $\beta(f)=-\mu_p$, $\beta(g)=-\mu_q$ and
\begin{equation}\label{eq:traces}
 \tr fg=2\cos(\alpha+\beta)+z,\qquad\tr fg^{-1}=2\cos(\alpha-\beta)-z,\qquad\gamma(f,g)=z(z-L).
\end{equation}
Every pair $(F,G)$ in $SL(2,\C)$ with $\tr F=2\cos\alpha$, $\tr G=2\cos\beta$ and $\gamma(F,G)\ne0$ is conjugate to
$(f,g_{z'})$ with $z'=\tr FG-2\cos(\alpha+\beta)$; the pair $(F,G^{-1})$ then has parameter $L-z'$. Thus $z\mapsto L-z$
and $z\mapsto\bar z$ are symmetries of everything below.

\begin{lemma}\label{lem:ellipse}
Let $f,g$ be elliptic. Then $\ \Si(z):=|z|+|z-L|=L\cosh\delta(f,g)$, and $|\gamma|+|\gamma+\tfrac14L^2|=\tfrac12\Si^2-\tfrac14L^2$.
\end{lemma}
\begin{proof}
With $\zeta=z-\frac L2$ we have $\gamma+\frac14L^2=\zeta^2$, and $\beta(f)\beta(g)=L^2$. By \eqref{eq:gm},
$L^2\cosh2\delta=4|\zeta|^2+4|\gamma|$, while
$\Si^2=|\zeta+\frac L2|^2+|\zeta-\frac L2|^2+2|\gamma|=2|\zeta|^2+\frac12L^2+2|\gamma|$. Hence $L^2\cosh2\delta=2\Si^2-L^2$,
which is $\Si=L\cosh\delta$; the second identity is the same computation.
\end{proof}

So the level sets of $\delta$ are the ellipses with foci $0$ and $L$ in the $z$ plane (foci $0$ and
$-\frac14\beta(f)\beta(g)$ in the $\gamma$ plane, as in \cite{GM1,M20}), the level sets of $\theta$ are the confocal
hyperbolas, and $\delta=0$ exactly on the focal segment $[0,L]$.

\paragraph{Parabolic generators.} When $p=q=\infty$ we have $f=X$, $g=Y_z$, $L=0$, $\gamma=z^2$ and $\Si=2|z|$.
The horoball $\{t>1\}$ at $\infty$ is the one on whose boundary $X$ translates by hyperbolic distance $1$.
Conjugating by $w\mapsto-1/w$ turns $Y_z$ into $w\mapsto w-z$, so the corresponding horoball of $Y_z$ at $0$ has
Euclidean diameter $1/|z|$, and the signed distance between the two horoballs is
\[ d(X,Y_z)=\log|z| . \]
This is the limit of the elliptic picture: $2\sin\alpha\sin\beta\cosh\delta=\frac12\Si\to|z|$ as $p,q\to\infty$ with
$z$ fixed. We use $\Si$ for all orders, and for $p=q=\infty$ the ``axial distance spectrum'' is the set of values
of $\log|z|$ at discrete groups. When exactly one generator is parabolic, $\Si=2|z|$ again.

\subsection{The sets $\cR(p,q)$ and $\cD(p,q)$}
Let $\Gamma_z=\langle f,g_z\rangle$ and
\[ \cD(p,q)=\{z:\ \Gamma_z\text{ is discrete and equal to }\langle f\rangle*\langle g_z\rangle\},\qquad
 \Si_\infty(p,q)=\inf_{\cD(p,q)}\Si . \]
Let $\cR(p,q)$ be the set of $z$ for which $\Gamma_z$ is discrete and $\Omega(\Gamma_z)/\Gamma_z$ is a sphere with four cone
points of orders $p,p,q,q$ (punctures when the order is $\infty$). For $p=q=\infty$ this is the Riley slice
\cite{KS,KoS,ASWY}. We use the following facts.
\begin{enumerate}
\item[(R1)] $\cD(p,q)$ is closed in $\C$: the representations $z\mapsto\Gamma_z$ of $\Z_p*\Z_q$ converge
algebraically as $z\to z_\infty\in\C$, and an algebraic limit of discrete, faithful, non-elementary representations is
discrete, faithful and non-elementary (Chuckrow, J{\o}rgensen \cite{Jorgensen}). In particular $\cD(p,q)$ does not
meet the focal segment $[0,L]$, where $\gamma=0$ or the axes meet.
\item[(R2)] $\cR(p,q)\subset\cD(p,q)$ is open, connected (an annulus) and contains a neighbourhood of $\infty$
\cite{KS,EMS1,EMS2}.
\item[(R3)] $\cD(p,q)=\overline{\cR(p,q)}$. For $p=q=\infty$ this follows from \cite{OM}; for elliptic generators
it is proved in \cite{EMS2} from the density theorem of Namazi and Souto \cite{NS}.
\end{enumerate}
The lower bounds of \S\ref{sec:lower} and of Theorem~\ref{thm:D} use only the definition of $\cD$ and (R1).

\subsection{Farey words}
For a rational $x=r/s\in[0,1]$ in lowest terms let $W_x$ be the word of length $2s$ whose $k$-th letter,
$k=0,\dots,2s-1$, is $f$ for even $k$ and $g$ for odd $k$, with exponent $(-1)^{\lceil kr/s\rceil}$. Thus
$W_0=fg$, $W_1=fg^{-1}$, $W_{1/2}=fg^{-1}f^{-1}g$. These are the Farey words of Keen and Series \cite{KS}; $W_x$
represents the simple closed curve of slope $x$ on the four-pointed sphere which separates one pair of cone points
from the other. Put $T_x(z)=\tr W_x$, a polynomial of degree $s$ in $z$. If $l<r$ are Farey neighbours with mediant
$m=l\oplus r$ and difference $d=l\ominus r$, then \cite{EMS1,EMS2}
\begin{equation}\label{eq:rec}
 T_m=C_m-T_lT_r-T_d,\qquad T_0=2\cos(\alpha+\beta)+z,\quad T_1=2\cos(\alpha-\beta)-z,\quad T_{1/0}=2,
\end{equation}
where $C_m=4(\cos^2\alpha+\cos^2\beta)$ if the denominator of $m$ is even and $C_m=8\cos\alpha\cos\beta$ if it is odd.
A \emph{cusp of slope $x$} is a point of $\partial\cR(p,q)$ at which $W_x$ is parabolic, so that $T_x=-2$; there is
one in each half-plane $\pm\im z>0$ for $0<x<1$, and the cusps are dense in $\partial\cR(p,q)$ \cite{McM,KS,EMS2}.

\begin{lemma}[decomposition]\label{lem:dec}
$W_x$ is alternating and cyclically reduced as a word in $\langle f\rangle*\langle g\rangle$. Up to cyclic rotation,
$W_x=PQ$ where $P$ is a conjugate of $f^{\pm1}$ and $Q=g^{\pm1}$ if the denominator of $x$ is odd; if it is even,
$W_x=PQ$ with $P$ a conjugate of $f^{\pm1}$ and $Q=f^{\pm1}$, and also $W_x=P'Q'$ with $P'$ a conjugate of $g^{\pm1}$
and $Q'=g^{\pm1}$.
\end{lemma}
\begin{proof}
Letters of even index are $f^{\pm1}$, those of odd index $g^{\pm1}$, and the length is even, so the cyclic word
alternates. Read indices modulo $2s$. The exponent of letter $k$ is $e_k=\varphi(kr\bmod2s)$, where $\varphi(\rho)=-1$
for $\rho\in\{1,\dots,s\}$ and $+1$ otherwise, because $\lceil kr/s\rceil$ is odd exactly when $kr\bmod2s\in\{1,\dots,s\}$.
The reflection $\rho\mapsto-\rho$ maps $\{1,\dots,s\}$ onto $\{s,\dots,2s-1\}$, the complement of $\{1,\dots,s\}$ except at
$\rho=0,s$. Hence $e_{-j}=-e_j$ for $j=1,\dots,s-1$ (then $jr\not\equiv0,s$ modulo $2s$, as $s\nmid j$). Letters $j$ and
$-j$ are of the same type, so the block of letters $-(s-1),\dots,s-1$ is $uf^{e_0}u^{-1}$, $u$ the product of the
letters $-(s-1),\dots,-1$, and the cyclic word is this block followed by the letter of index $s$, which is $g^{\pm1}$ if
$s$ is odd and $f^{\pm1}$ if $s$ is even. If $s$ is even then $r$ is odd, and there is an odd $k_1$ with $k_1r\equiv1$
modulo $2s$. The reflection $\rho\mapsto2-\rho$ maps $\{1,\dots,s\}$ onto the complement of $\{1,\dots,s\}$ except at
$\rho=1,s+1$, so $e_{k_1-j}=-e_{k_1+j}$ for $j=1,\dots,s-1$: the block centred at $k_1$ is a conjugate of
$g^{\pm1}$, and the remaining letter $k_1+s$ has odd index.
\end{proof}

\subsection{Equal orders: the half traces}
Let $p=q$, so $L=\mu=\mu_p$ and \eqref{eq:rec} reads $T_m=8-2\mu-T_lT_r-T_d$ for every $m$. Define functions $t_x$ on the
double cover on which $\sqrt{\mu-z}$ and $\sqrt{-z}$ are defined by
\begin{equation}\label{eq:half}
 t_0=\sqrt{\mu-z},\qquad t_1=i\sqrt{-z},\qquad t_{1/0}=0,\qquad t_{l\oplus r}=t_lt_r-t_{l\ominus r}.
\end{equation}
\begin{lemma}[Markov form]\label{lem:markov}
For every Farey triangle $(l,r,d)$, $\ t_l^2+t_r^2+t_d^2-t_lt_rt_d=\mu$, and for every slope $T_x=2-t_x^2$.
\end{lemma}
\begin{proof}
Both hold for the triangle $(0,1,1/0)$: $t_0^2+t_1^2=\mu$, $2-t_0^2=T_0$, $2-t_1^2=T_1$, $2-0=T_{1/0}$. Let
$Q(a,b,c)=a^2+b^2+c^2-abc$. Replacing $c$ by $ab-c$ does not change $Q$, which gives the first identity on the
neighbouring triangle $(l,r,l\oplus r)$. For the second, with $t_m=t_lt_r-t_d$,
\[ \bigl(2-t_m^2\bigr)-\bigl(8-2\mu-(2-t_l^2)(2-t_r^2)-(2-t_d^2)\bigr)=2\mu-2Q(t_l,t_r,t_d)=0 .\qedhere\]
\end{proof}
So $W_x$ is parabolic ($T_x=-2$) when $t_x=\pm2$, elliptic of order $n$ with $T_x=-2\cos(\pi/n)$ when
$t_x=\pm2\cos(\pi/2n)$, and $T_x=2$ when $t_x=0$. The triples $(t_l,t_r,t_d)$ are the characters of a
once-punctured torus (or one-cone torus) group which contains $\Gamma_z$ with index two.

For two parabolics we shall need one result from \cite{FS}. There $\mu=0$; write $s=\sqrt{-z}$ with
$\re s>0$ for $z\notin[0,\infty)$, so that $t_0=s$, $t_1=is$ and each $t_x$ is a polynomial in $s$. The Farey
\emph{ancestors} of a slope $x\in(0,1)$ are the slopes of $[0,1]$ met on the path from the edge $(0,1)$ to $x$ in
the Farey triangulation, the endpoints $0$ and $1$ included.

\begin{theorem}[slit plane theorem, \cite{FS}]\label{thm:slit}
Let $p=q=\infty$ and $x\in\Q\cap(0,1)$. There is a domain $V_x\subset\{\im z>0\}$ such that
\begin{enumerate}
\item $T_x:V_x\to\C\setminus[2,\infty)$ is a biholomorphism, and the point of $V_x$ with $T_x=-2$ is the cusp $z_x$ of
slope $x$ in the upper half-plane (the endpoint of the rational pleating ray of slope $x$ \cite{KS,KoS});
\item $V_x\subset V_w$ for every Farey ancestor $w\in(0,1)$ of $x$;
\item $V_x=\{z:\ \im z>0,\ \re t_w(z)>0\text{ for }w=x\text{ and for every Farey ancestor }w\text{ of }x\}$, and
$t_x$ maps $V_x$ bijectively onto $\{\re t>0\}$.
\end{enumerate}
\end{theorem}
Parts (1) and (2) are the nested sheets theorem of \cite{FS}; part (3) is its ``tip count'' lemma, which shows that
$t_x$ is proper of degree one from the set on the right to the half-plane, combined with (1) and (2). In particular
$T_x^{-1}$ has a branch on the plane cut along $[2,\infty)$ which carries $-2$ to the cusp, and the image of the
segment $[-2,2)$ under it is an arc in the complement of the Riley slice, the \emph{extended ray} of slope $x$, on
which $t_x$ decreases from $2$ to $0$.

\section{The structure of the spectrum}\label{sec:structure}

We first recall the bottom of the spectrum, combining \cite{GMProc,GM1,GMM2}.

\begin{theorem}\label{thm:delta1}
The infimum $\delta_1(p,q)$ of the non-zero distances between axes of elliptics of orders $p$ and $q$, not both $2$,
in a discrete group is attained. For $p\ge7$ and $q\ge2$,
\[ \tfrac12\Si_1(p,q)=2\sin\tfrac\pi p\sin\tfrac\pi q\cosh\delta_1(p,q)=
 \begin{cases}\cos\frac{2\pi}p,&q=p,\\ \cos\frac\pi p,&q=3,\\ 1,&\text{otherwise,}\end{cases} \]
and for $2\le p\le q\le6$ the values of $\frac12\Si_1(p,q)$ are
\begin{center}\small\begin{tabular}{c|ccccc}
 & $2$&$3$&$4$&$5$&$6$\\\hline
$2$&&$1.765$&$1.538$&$1.300$&$1.224$\\
$3$&&$1.618$&$\sqrt2$&$1.401$&$1$\\
$4$&&&$1.366$&$1$&$1$\\
$5$&&&&$1$&$1$\\
$6$&&&&&$1$
\end{tabular}\end{center}
The extremal groups are subgroups of reflection groups or $\Z_2$-extensions of such: tetrahedral groups for
$p,q\le6$, the $(2,3,p)$ triangle group for $p\ge7$ and $q\in\{2,3,p\}$, and pentahedral and hexahedral reflection
groups otherwise \cite{GM1,CM,GMM2}.
\end{theorem}

We shall also use two standard facts. An elliptic of order $p\ge7$ in a Kleinian group has a \emph{simple} axis: its
translates are disjoint from it or equal to it. And if two elliptics in a discrete group have axes which meet in
$\HH^3$ or at infinity, they generate a finite or a Euclidean group. Both follow from the classification of the
elementary discrete groups \cite{Beardon}. In particular, if $\langle f,g\rangle$ is discrete, $p,q$ are not both $2$
and $\delta(f,g)>0$, then $\langle f,g\rangle$ is Kleinian.

\begin{proof}[Proof of Theorem~\ref{thm:A}, parts \textup{(1)--(3)}]
Let $z_n$ be parameters of pairwise non-conjugate discrete groups $\Gamma_{z_n}$ with $0<\delta\le\delta^*$ for some
$\delta^*$. They lie in a compact ellipse, so after passing to a subsequence $z_n\to z_\infty$, and the $z_n$ are
distinct. By the theorem of J{\o}rgensen and Klein \cite{Jorgensen,JK} the group $\Gamma_{z_\infty}$ is discrete and non-elementary, and for
large $n$ the assignment $f\mapsto f$, $g_{z_\infty}\mapsto g_{z_n}$ extends to a homomorphism
$\Gamma_{z_\infty}\to\Gamma_{z_n}$. Suppose $\Gamma_{z_\infty}$ is not the free product. Then some word $w$ in $f,g$ which is
not trivial in $\Z_p*\Z_q$ is trivial in $\Gamma_{z_\infty}$, and therefore in $\Gamma_{z_n}$ for all large $n$. But the
entries of $w(f,g_z)\mp1$ are polynomials in $z$ which do not all vanish identically, since $w\ne1$ in $\Gamma_z$ for
$z\in\cD(p,q)\ne\emptyset$; they have finitely many common zeros, and the $z_n$ are infinitely many. So
$z_\infty\in\cD(p,q)$ and $\delta(z_\infty)\ge\dinf(p,q)$.

Hence for $\delta^*<\dinf(p,q)$ there are only finitely many discrete groups with $0<\delta\le\delta^*$, which is
(2), and each $\delta_n(p,q)<\dinf(p,q)$ is a minimum over a finite set of groups none of which is a free product. The
infimum $\dinf(p,q)$ is attained because $\cD(p,q)$ is closed (R1) and $\Si$ is proper. This is (1), with the
understanding that the sequence $\delta_n$ increases strictly until it reaches $\dinf$, if it does. For (3):
$\cD(p,q)=\overline{\cR(p,q)}$ is connected and unbounded by (R2), (R3), so the continuous function $\delta$ takes
every value in $[\dinf,\infty)$ on it; and for $\delta>\dinf$ the connected open set $\cR(p,q)$ has points on both
sides of the ellipse of level $\delta$, so it meets that ellipse in a non-empty relatively open set, whose points
give infinitely many groups, of which only finitely many are conjugate to any given one.
\end{proof}

The same argument applies to two parabolics, with $|z|$ in place of $\Si$ and the Shimizu--Leutbecher inequality
$|z|\ge1$ to keep the limit non-elementary: for every $r<|\zs|$ only finitely many discrete groups
$\langle X,Y_z\rangle$ have $|z|\le r$, and discrete groups which are not free can accumulate only at points of $\cD$.

\begin{proof}[Proof of Theorem~\ref{thm:A}\,\textup{(4)}]
Let $\langle f,g\rangle$ be discrete with $\delta=\delta(f,g)>0$ and $q\ge3$. If $q$ is even, $\phi=g^{q/2}$ has
the axis of $g$ and there is nothing to prove. If $p=q$ there is a half turn $\psi$, about a line through the
midpoint of the common perpendicular of the two axes and orthogonal to it, which exchanges the axes and has
$\psi f\psi=g^{\pm1}$; then $\langle f,\psi\rangle$ contains $\langle f,g\rangle$ with index at most two, so it is discrete,
and $\delta(f,\psi)=\frac12\delta(f,g)$. So let $p\ne q$ and $f'=gfg^{-1}$, an elliptic of order $p$ with axis
$g(\ax f)\ne\ax f$ (an elliptic of order at least three which preserves a line has that line as its axis).

Suppose first that the axes of $f$ and $f'$ are disjoint, which is always the case when $p\ge7$. There is a half
turn $\phi$, about a line through the midpoint of their common perpendicular and orthogonal to it, with
$\phi f\phi^{-1}=f'$. Then $\langle f,\phi\rangle$ contains $\langle f,f'\rangle\subset\langle f,g\rangle$ with index at
most two, so it is discrete, and $\delta(f,\phi)=\frac12\delta(f,f')>0$. Let $x_0$ and $y_0$ be the feet of the
common perpendicular of $\ax f$ and $\ax g$ on these axes. The points $x_0$ and $g(x_0)$ lie at distance $\delta$ from
$y_0$ on geodesics orthogonal to $\ax g$ which meet at the angle $2\pi/q$, and $\delta(f,f')\le\rho(x_0,g(x_0))$. By the
hyperbolic law of cosines
$\cosh2\delta(f,\phi)\le\cosh^2\delta-\sinh^2\delta\cos\frac{2\pi}q$, that is,
\[ \cosh^2\delta(f,\phi)\le\cosh^2\delta-\sinh^2\delta\cos^2\tfrac\pi q\le\cosh^2\delta . \]
If the axes of $f$ and $f'$ meet, then $p\le6$ and $\langle f,f'\rangle$ is a spherical or Euclidean triangle group
containing $[f,g]$, which is then elliptic or parabolic. The discrete groups generated by two elliptics with
elliptic or parabolic commutator are listed in \cite{MMec}: $\gamma(f,g)=-2-2\cos\frac\pi n$ with
$n\in\{2,3,4,5,6,\infty\}$, or $\gamma(f,g)=-2-2\cos\frac{2\pi}5$. Since
$\gamma(f,g^2)=4\cos^2\frac\pi q\,\gamma(f,g)$ and $\gamma(f,hfh^{-1})=\gamma(f,h)(\gamma(f,h)+\mu_p)$, and two elliptics
of order $p$ have axes which meet exactly when their $\gamma$ lies in $[-\mu_p^2/4,0]$, one finds for $p\ne q$
\cite[\S5]{M20} that the axes of $f$ and $g^2fg^{-2}$ are disjoint except for $(p,q)=(4,3)$ with $\gamma(f,g)=-2$, where
$\delta(f,g)=\delta_1(3,4)>\delta_1(2,4)$ directly. (For $p=q=3$ this fails, at $\gamma=-3$ and
$\gamma=-2-2\cos\frac{2\pi}5$, which is why equal orders were treated first.) In the remaining cases the argument
above applies to $g^2$, a rotation about $\ax g$ through $4\pi/q$, in place of $g$.

For the last statement, let $\langle\phi\rangle*\langle f\rangle$ be a discrete free product with $\phi$ of order two.
By Lemma~\ref{lem:pairs} below, $\langle f,\phi f\phi\rangle$ is a discrete free product $\Z_p*\Z_p$, and the half turn
$\phi$ preserves the common perpendicular of the axes of $\phi$ and $f$, so the axis of $\phi f\phi$ is at distance
$2\delta(f,\phi)$ from that of $f$. Hence $2\dinf(2,p)\ge\dinf(p,p)$. Conversely let $\langle f\rangle*\langle f'\rangle$
be a discrete free product of elliptics of order $p$ at distance $\dinf(p,p)$ and $\phi$ a half turn with
$\phi f\phi=f'$. Then $\langle f,\phi\rangle$ is discrete. The involution $\phi$ is not in
$\langle f,f'\rangle$, because the two free factors are not conjugate in the free product; so
$\langle f,\phi\rangle=(\langle f\rangle*\langle f'\rangle)\rtimes\langle\phi\rangle$, which is the free product
$\langle f\rangle*\langle\phi\rangle$. Its axes are at distance $\frac12\dinf(p,p)$.
\end{proof}

\begin{remark}\label{rem:M20}
In \cite{M20} part (4) is stated as $\delta_n(2,p)\le\delta_n(p,q)$ for all $n$. The construction above gives a map
from the discrete groups with orders $(p,q)$ to those with orders $(2,p)$ which does not increase the distance; the
inequality for $n\ge2$ would need this map to be injective on distances, for which we have no argument when
$p\ne q$. When $p=q$ the map is $\delta\mapsto\frac12\delta$, which is injective, so $\delta_n(2,p)\le\frac12\delta_n(p,p)$ for
every $n$ for which $\delta_n(p,p)$ is defined. For two parabolic
generators the groups realising the discrete part of the spectrum are known: by \cite{A1,A2} a discrete group
$\langle X,Y_z\rangle$ which is not free is a two-bridge link group or a Heckoid group, and is geometrically finite.
\end{remark}

\section{Lower bounds for $\dinf(p,q)$}\label{sec:lower}

\subsection{Subgroups of a free product}

\begin{lemma}\label{lem:pairs}
Let $\Gamma=\langle f\rangle*\langle g\rangle$ with $f,g$ of orders $p,q\in\{2,3,\dots,\infty\}$, not both $2$, and let
$h\in\Gamma$. Then $\langle f,hgh^{-1}\rangle=\langle f\rangle*\langle hgh^{-1}\rangle$, and if $h\notin\langle f\rangle$ then
$\langle f,hfh^{-1}\rangle=\langle f\rangle*\langle hfh^{-1}\rangle$.
\end{lemma}
\begin{proof}
$\Gamma$ acts on its Bass--Serre tree with trivial edge stabilisers; $\langle f\rangle$ and $\langle g\rangle$ are the
stabilisers of adjacent vertices $v_f,v_g$, and a non-trivial element of a vertex stabiliser fixes that vertex only.
The two subgroups $A,B$ in question fix distinct vertices $u\ne w$ ($v_f\ne hv_g$, respectively $v_f\ne hv_f$). Cut the
tree at the midpoint of the first edge of the path from $u$ to $w$ into $T_u\ni u$ and $T_w\ni w$. A non-trivial
element of $A$ fixes $u$ and no edge, so it maps $T_w$ into $T_u$; likewise $B\setminus\{1\}$ maps $T_u$ into $T_w$.
By the ping-pong lemma $\langle A,B\rangle=A*B$ (if $A$ and $B$ both have order two, use the action on the
path from $u$ to $w$ instead).
\end{proof}

A subgroup of a discrete group is discrete. So if $z\in\cD(p,q)$, the pairs of Lemma~\ref{lem:pairs} give points of
$\cD(p,q)$, of $\cD(p,p)$ and, by symmetry, of $\cD(q,q)$; and $\gamma\ne0$ for these pairs, since two elements with a
common fixed point do not generate a non-elementary group.

\begin{lemma}\label{lem:par}
Let $z\in\cD(p,q)$ and $h\in\Gamma_z$.
\begin{enumerate}
\item If $P,Q\in\Gamma_z$ are conjugates of $f^{\pm1}$ and $g^{\pm1}$ and $T=\tr PQ$, then one of $z'=T-2\cos(\alpha+\beta)$
and $L-z'$ lies in $\cD(p,q)$; hence $|T-2\cos(\alpha+\beta)|+|T-2\cos(\alpha-\beta)|\ge\Si_\infty(p,q)$.
\item If $h\notin\langle f\rangle$ and $G=\gamma(f,h)$, then $\gamma(f,hfh^{-1})=G(G+\mu_p)$, so $G+\mu_p\in\cD(p,p)$ and
$|G|+|G+\mu_p|\ge\Si_\infty(p,p)$. The same holds for a conjugate of $f^{\pm1}$ in place of $f$, and for $g$ with $\mu_q$
and $\Si_\infty(q,q)$.
\end{enumerate}
\end{lemma}
\begin{proof}
(1) is Lemma~\ref{lem:pairs} with \eqref{eq:traces}, as $2\cos(\alpha-\beta)-L=2\cos(\alpha+\beta)$. (2) is the identity
$\gamma(f,hfh^{-1})=\gamma(f,h)\bigl(\gamma(f,h)-\beta(f)\bigr)$ of \cite{GM1}, and $z''(z''-\mu_p)=G(G+\mu_p)$ for $z''=G+\mu_p$.
\end{proof}

\begin{proposition}[tests]\label{prop:tests}
Let $z\in\cD(p,q)$, let $x$ be a slope, $T=T_x(z)$, $n\ge1$, and let $U_k$ be the Chebyshev polynomial with
$U_k(2\cos\vartheta)=\sin((k+1)\vartheta)/\sin\vartheta$.
\begin{enumerate}
\item[\textup{(O)}] If the denominator of $x$ is odd, put $z'=T-2\cos(\alpha+\beta)$ and $G_n=z'(z'-L)\,U_{n-1}(T)^2$. Then
\[ |z'|+|z'-L|\ge\Si_\infty(p,q),\qquad |G_n|+|G_n+\mu_p|\ge\Si_\infty(p,p),\qquad|G_n|+|G_n+\mu_q|\ge\Si_\infty(q,q). \]
\item[\textup{(E)}] If the denominator of $x$ is even, put $G=T-2$ and $G_n=G(G+\mu_p)U_{n-1}(T)^2$. Then
\[ |G|+|G+\mu_p|\ge\Si_\infty(p,p),\qquad|G_n|+|G_n+\mu_p|\ge\Si_\infty(p,p), \]
and the same with $q$ in place of $p$ throughout.
\end{enumerate}
\end{proposition}
\begin{proof}
Write $W_x=PQ$ as in Lemma~\ref{lem:dec}. The first inequality of (O) is Lemma~\ref{lem:par}(1). In case (E),
$P=uf^{\pm1}u^{-1}$ and $Q=f^{\pm1}$, so $\tr W_x-2$ is $\gamma(f,u)$ or $-\mu_p-\gamma(f,u)$, which have the same value of
$|G|+|G+\mu_p|$; and $u\notin\langle f\rangle$, since otherwise $W_x$ would be a power of $f$, whereas it is alternating
and cyclically reduced of length at least four. Lemma~\ref{lem:par}(2) gives the first inequality of (E). For the
powers: $P$ and $Q$ fix distinct vertices of the tree, so $\langle P,Q\rangle=\langle P\rangle*\langle Q\rangle$ by the proof
of Lemma~\ref{lem:pairs}, and $W^n=(PQ)^n$ is a reduced word of length $2n$ in this free product; hence
$W^n\notin\langle P\rangle$, also when $P$ is parabolic. Now $\gamma(P,W^n)=\gamma(P,W)U_{n-1}(T)^2$ and
$\gamma(P,W)=\gamma(P,PQ)=\gamma(P,Q)$, which is $z'(z'-L)$ for odd denominators and $G(G+\mu_p)$ for even ones, by
Lemma~\ref{lem:par}. Apply Lemma~\ref{lem:par}(2) to $P$ and $h=W^n$, and in the same way to $Q$ or $P'$.
\end{proof}

For two parabolics, where $\Si=2|z|$, these read: \emph{if $z\in\cD(\infty,\infty)$ then $|T_x(z)-2|\ge\frac12\Si_\infty$ and
$|T_x(z)-2|^2|U_{n-1}(T_x(z))|^2\ge\frac12\Si_\infty$ for every slope $x$ and every $n\ge1$.} The powers matter: with $n=1$
only, the method below stalls at $\Si=2.92$ until denominators reach $70$.

\subsection{From a cover to a bound}
By the symmetries it is enough to consider $R=\{\re z\ge L/2,\ \im z\ge0\}$.

\begin{proposition}[descent]\label{prop:descent}
\textup{(a) Equal orders.} Let $\sigma\le\Si_\infty(p,p)$ be known and $T^*>\sigma$. Suppose $\{z\in R:\sigma\le\Si(z)<T^*\}$ is
covered by finitely many closed boxes, on each of which one of the inequalities of Proposition~\ref{prop:tests}
fails strictly when $\Si_\infty$ is replaced by $\Si(z)$: for instance $|G_n(z)|+|G_n(z)+\mu_p|<\Si(z)$ throughout the box.
Then $\Si_\infty(p,p)\ge T^*$.

\textup{(b) Unequal orders.} Let $T_p\le\Si_\infty(p,p)$ and $T_q\le\Si_\infty(q,q)$ be known. Suppose
$\{z\in R:\Si(z)<T^*\}$ is covered by finitely many closed boxes, on each of which either an inequality of
Proposition~\ref{prop:tests} involving $\Si_\infty(p,p)$ or $\Si_\infty(q,q)$ fails strictly with these replaced by $T_p$,
$T_q$, or the first inequality of \textup{(O)} fails strictly with $\Si_\infty(p,q)$ replaced by $\Si(z)$. Then
$\Si_\infty(p,q)\ge T^*$.
\end{proposition}
\begin{proof}
(a) By compactness there is $\eta>0$ such that the left side is at most $\Si(z)-\eta$ on every box. Suppose
$m=\Si_\infty(p,p)<T^*$ and take $z\in\cD(p,p)\cap R$ with $\Si(z)<\min(T^*,m+\eta)$. Then $z$ lies in a box, and
Proposition~\ref{prop:tests} gives $m\le\Si(z)-\eta<m$. (b) is the same: a point of $\cD(p,q)$ in a box of the first kind
contradicts Proposition~\ref{prop:tests} outright, and in a box of the second kind it gives
$\Si_\infty(p,q)\le\Si(z)-\eta$.
\end{proof}

The argument uses a minimising sequence and does not need $\cD$ to be closed. A family of orders is treated in the
same way with boxes in $(\sin\alpha,\sin\beta,z)$: the slice of such a cover at the parameters of a given pair is a
cover for that pair.

\paragraph{Starting values.} For two parabolics $\sigma=2$ (Shimizu--Leutbecher). For $p\ge7$, J{\o}rgensen's
inequality gives $|z||z-\mu_p|=|\gamma|\ge1-\mu_p$, and $|z||z-\mu_p|\le\frac14\Si^2$, so $\sigma=2\sqrt{1-\mu_p}$. For
$3\le p\le6$ the certificates start from $\sigma=\mu_p+0.05$, far below the values $\Si_1=3.236,\,2.732,\,2,\,2$ of
Theorem~\ref{thm:delta1}; note that $\delta>0$ in a discrete free product with $p,q\ge3$, by (R1). For unequal orders no
starting value is needed, because the tests cover the whole ellipse, focal segment included.

\subsection{The certificates}\label{sec:cert1}
Each certificate is a finite list of boxes, each with a slope $x$, a power $n$ and the inequality used. The
program evaluates the recursion \eqref{eq:rec} with first order Taylor models: for every quantity a complex ball
for its value at the centre of the box, and balls enclosing its partial derivatives (in $z$ and, for families, in
$\sin\alpha$, $\sin\beta$) over the whole box; its range over the box then lies within the centre value plus
$\sum_k|\partial_k|\cdot\mathrm{radius}_k$, by the mean value theorem on a convex box. Balls are held in IEEE
doubles with explicit rounding margins. The right side $\Si(z)$ is bounded below on the box by
$\operatorname{dist}(0,\cdot)+\operatorname{dist}(L,\cdot)$. Two points were essential. Plain ball arithmetic on
\eqref{eq:rec} overestimates by factors of $10^4$, which the mean value form removes. And along a run of $k$ Farey
steps towards the same endpoint the three-term recursion has ball bounds growing like $2^k$ although the true values
rotate; such runs are evaluated by binary powers of the affine map $(T_j,T_{j-1})\mapsto(C-T_{\rm fixed}T_j-T_{j-1},T_j)$,
and $U_{n-1}$ by doubling formulas. The slope and power for a box are found by a floating point search (denominators
up to about $3/\sqrt{\text{width}}$, powers $n\le48$) which plays no role in the proof; a box which is not certified
is bisected, and boxes are stored by their endpoints, so that adjacent boxes share faces exactly.

\begin{table}[t]\centering\small
\begin{tabular}{rcccccc}\toprule $p$ & $\mu_p$ & $T$ & $\Si$ at slope $\sqrt2-1$ & $\Si_1$ & $\delta_1(p,p)$ & $\dinf(p,p)\ge$\\\midrule
$3$ & 3.0000 & 3.802 & 3.8036 & 3.236 & 0.3941 & 0.7158\\
$4$ & 2.0000 & 3.588 & 3.5913 & 2.732 & 0.8314 & 1.1889\\
$5$ & 1.3820 & 3.447 & 3.4504 & 2.000 & 0.9136 & 1.5643\\
$6$ & 1.0000 & 3.355 & 3.3591 & 2.000 & 1.3170 & 1.8806\\
$7$ & 0.7530 & 3.295 & 3.2982 & 1.247 & 1.0905 & 2.1559\\
$8$ & 0.5858 & 3.251 & 3.2561 & 1.414 & 1.5286 & 2.3987\\
$9$ & 0.4679 & 3.222 & 3.2260 & 1.532 & 1.8551 & 2.6173\\
$10$ & 0.3820 & 3.200 & 3.2038 & 1.618 & 2.1226 & 2.8151\\
$11$ & 0.3175 & 3.182 & 3.1870 & 1.683 & 2.3517 & 2.9955\\
$12$ & 0.2679 & 3.172 & 3.1741 & 1.732 & 2.5534 & 3.1627\\
$13$ & 0.2291 & 3.160 & 3.1638 & 1.771 & 2.7341 & 3.3161\\
$14$ & 0.1981 & 3.153 & 3.1557 & 1.802 & 2.8981 & 3.4597\\
$15$ & 0.1729 & 3.144 & 3.1490 & 1.827 & 3.0486 & 3.5929\\
$16$ & 0.1522 & 3.142 & 3.1435 & 1.848 & 3.1877 & 3.7197\\
$20$ & 0.0979 & 3.127 & 3.1291 & 1.902 & 3.6594 & 4.1569\\
$30$ & 0.0437 & 3.112 & 3.1146 & 1.956 & 4.4944 & 4.9587\\
$50$ & 0.0158 & 3.103 & 3.1071 & 1.984 & 5.5280 & 5.9751\\
$100$ & 0.0039 & 3.099 & 3.1039 & 1.996 & 6.9192 & 7.3591\\
$\infty$ & 0 & 3.102 & 3.1029 & 2 & -- & --\\
\bottomrule\end{tabular}
\caption{Equal orders. $T$ is the certified lower bound for $\Si_\infty(p,p)=\mu_p\cosh\dinf(p,p)$; the next column is the
value of $\Si$ at the boundary point of slope $\sqrt2-1$ (numerical; an upper bound for $\Si_\infty$, and
conjecturally equal to it); $\Si_1$ is the value for all discrete groups (Theorem~\ref{thm:delta1}); the last columns
are $\delta_1(p,p)$ and the certified bound $\arccosh(T/\mu_p)\le\dinf(p,p)$.}\label{tab:eq}
\end{table}

\begin{table}[t]\centering\footnotesize
\begin{tabular}{r|ccccccccccc}
$p\backslash q$ & $3$ & $4$ & $5$ & $6$ & $7$ & $8$ & $9$ & $10$ & $12$ & $20$ & $\infty$\\\hline
$3$ & \textbf{3.802} & 3.662 & 3.546 & 3.466 & 3.410 & 3.373 & 3.342 & 3.321 & 3.291 & 3.241 & 3.207\\
$4$ &  & \textbf{3.588} & 3.515 & 3.462 & 3.423 & 3.395 & 3.376 & 3.363 & 3.341 & 3.310 & 3.291\\
$5$ &  &  & \textbf{3.447} & 3.402 & 3.370 & 3.349 & 3.336 & 3.325 & 3.311 & 3.285 & 3.269\\
$6$ &  &  &  & \textbf{3.355} & 3.325 & 3.304 & 3.290 & 3.279 & 3.264 & 3.244 & 3.231\\
$7$ &  &  &  &  & \textbf{3.295} & 3.273 & 3.258 & 3.249 & 3.233 & 3.213 & 3.198\\
$8$ &  &  &  &  &  & \textbf{3.251} & 3.239 & 3.227 & 3.212 & 3.191 & 3.178\\
$9$ &  &  &  &  &  &  & \textbf{3.222} & 3.212 & 3.197 & 3.176 & 3.161\\
$10$ &  &  &  &  &  &  &  & \textbf{3.200} & 3.185 & 3.163 & 3.151\\
$12$ &  &  &  &  &  &  &  &  & \textbf{3.172} & 3.148 & 3.134\\
$20$ &  &  &  &  &  &  &  &  &  & \textbf{3.127} & 3.112\\
$\infty$ &  &  &  &  &  &  &  &  &  &  & \textbf{3.102}\\
\end{tabular}
\caption{Certified lower bounds $T(p,q)$ for $\Si_\infty(p,q)=4\sin\frac\pi p\sin\frac\pi q\cosh\dinf(p,q)$.}\label{tab:ne}
\end{table}

\begin{proof}[Proof of Theorem~\ref{thm:T}]
Proposition~\ref{prop:descent} with the certificates \texttt{cert\_p\_q}; the unequal pairs use the diagonal values as
$T_p$, $T_q$. For orders $(2,q)$ use Theorem~\ref{thm:A}(4): $\dinf(2,q)=\frac12\dinf(q,q)$.
\end{proof}

\begin{proof}[Proof of Theorem~\ref{thm:B}, lower bound]
The claim is $\Si_\infty(p,q)\ge3+\sin\alpha\sin\beta$. In a family the target on a box is taken as $3$ plus the product
of the upper ends of the intervals of $\sin\alpha$ and $\sin\beta$, and the thresholds for the tests involving
$\Si_\infty(p,p)$, $\Si_\infty(q,q)$ as $3+\sin^2\alpha$, $3+\sin^2\beta$ at the lower ends, which step (i) justifies.
(i) $p=q\ge7$ or both parabolic: one cover in $(\sin\alpha,z)$, $0\le\sin\alpha\le\sin\frac\pi7$, with
$\sigma=2\sqrt{1-4\sin^2\alpha}$. (ii) $3\le p,q\le6$: Table~\ref{tab:ne}, whose ten entries exceed $3+\sin\alpha\sin\beta$
by at least $0.033$. (iii) $p\in\{3,\dots,20\}$ fixed and $q\ge7$ or parabolic: for each $p$ one cover in
$(\sin\beta,z)$, $0\le\sin\beta\le\sin\frac\pi7$, with $T_p$ from Table~\ref{tab:eq} or from step (i). (iv) $p,q\ge21$ or
parabolic: one cover in $(\sin\alpha,\sin\beta,z)$. For rotations which are not primitive, apply the bound $\Si\ge3$ to
the primitive generators of $\langle f\rangle$, $\langle g\rangle$, which have the same axes, and use Lemma~\ref{lem:ellipse}
with $\beta(f)\beta(g)=16\sin^2\frac{k\pi}p\sin^2\frac{l\pi}q\ge L^2$.
\end{proof}

\begin{proof}[Proof of Theorem~\ref{thm:B}, upper bound]
The commutator $W_{1/2}=[f,g^{-1}]$ is parabolic when $\gamma=z(z-L)=-4$, that is at
$z_{1/2}=\frac L2\pm i\sqrt{4-L^2/4}$, and $|z_{1/2}|=|z_{1/2}-L|=2$. These are the cusps of slope $\frac12$, which are
points of $\cD(p,q)$: for two parabolics by \cite{KS,KoS}, and for finite orders by
\cite[Corollary ``Cusp groups'']{EMS3}, which is in preparation. Given this, $\Si_\infty(p,q)\le\Si(z_{1/2})=4$. Without it, the
group with $T_0=\tr fg=-2$ is the $(p,q,\infty)$ triangle group, a discrete free product, with
$z=-2-2\cos(\alpha+\beta)$ and $\Si=2|z|+L=4(1+\cos\alpha\cos\beta)$.
\end{proof}

\begin{remark}\label{rem:lower}
(a) Every point strictly inside the extremal ellipse is excluded by some test (compare \S\ref{sec:minimum}), so any
$T^*<\Si_\infty$ can be certified in principle. The cost grows as $T^*\to\Si_\infty$, because near the point of tangency
the excluding slopes have denominators which grow geometrically; with double precision the runs stop about $10^{-3}$
below $\Si_\infty$, at denominators near $400$. For two parabolics \S\ref{sec:minimum} removes this limit.
(b) $\Si_\infty(p,p)$ appears to decrease in $p$ to the value $3.1029$ for two parabolics, but $\Si_\infty(p,\infty)$ is not
monotone: the certified bounds are $3.207$, $3.291$, $3.269$, $3.231$, $3.198$ for $p=3,\dots,7$, each within $0.006$ of the
numerical value.
(c) For $p,q\ge7$ the value for all discrete groups is $\Si_1=2$ (or $2\cos\frac{2\pi}p$ for $q=p$), attained by groups
which are not free products; freeness raises it beyond $3.1$.
(d) The covers for Theorem~\ref{thm:B} took between ten seconds and half an hour each. A bound of the same shape with
larger constants is a matter of machine time, within the limits $3.103$ for the constant term and the margin $0.033$
at $(3,6)$.
\end{remark}

\section{The closest axes belong to geometrically infinite groups}\label{sec:infinite}

In this section a \emph{cusp} is a cusp $z_x$ of slope $x\in\Q\cap(0,1)$, its complex conjugate, or one of the two real
cusps of slopes $0$ and $1$, at which $fg$, respectively $fg^{-1}$, is parabolic and $\Gamma_z$ is the $(p,q,\infty)$
triangle group. We use two results on the slices $\cR(p,q)$, $3\le p\le q\le\infty$. For finite orders the theorem of this section is
also proved in \cite{EMS3}, by the same argument.

\begin{enumerate}
\item[(S1)] \emph{Shape of a cusp.} At a non-real cusp $z_x$ the root of $T_x+2$ is simple, and in the coordinate
$X+iY=-F'(z_x)(z-z_x)$, $F=T_x^2-4$, the slice $\cR(p,q)$ contains every point near $z_x$ outside a region
$\{X>0,\ Y^2\le kX^3\}$ \cite{EMS2}. So $\cR(p,q)$ contains truncated straight sectors with vertex $z_x$ of every opening less
than $2\pi$. All that is used below is that it contains such sectors of some opening greater than $\pi$, and
\cite[Corollary ``The slice at a cusp'']{EMS3} gives every opening less than $200^\circ$.
\item[(S2)] \emph{Cusp groups.} At a cusp $z_x$ the group $\Gamma_{z_x}$ is discrete, geometrically finite, equal to the
free product, and its parabolic elements are the conjugates of powers of $W_x$. The quotient of its convex core, with
a neighbourhood of the cusp removed, is the standard orbifold $M_{p,q}$ (a ball with two unknotted singular arcs of
orders $p$ and $q$) with the pared annulus around the curve of slope $x$ on its boundary sphere. That the group is
discrete and equal to the free product is \cite[Corollary ``Cusp groups'']{EMS3}; geometric finiteness, the parabolics
and the standard core are proved in \cite{EMS2}.
\end{enumerate}

\begin{proposition}\label{prop:nocusp}
Let $E\subset\C\setminus\cR(p,q)$ be open with boundary a $C^1$ curve near a point $z^*\in\partial E$. Then $z^*$ is not a
non-real cusp.
\end{proposition}
\begin{proof}
At a $C^1$ boundary point $E$ contains truncated straight sectors of every opening less than $\pi$ about the inner
normal. Two sectors with the same vertex whose openings add up to more than $2\pi$ meet in an open set. By (S1), in either
form, $E$ would meet $\cR(p,q)$.
\end{proof}

\begin{proposition}\label{prop:gf}
Let $3\le p\le q<\infty$ and let $z^*\in\cD(p,q)$ be such that $\Gamma_{z^*}$ is geometrically finite and contains a
parabolic element. Then $z^*$ is a cusp.
\end{proposition}
\begin{proof}
Let $\Gamma=\Gamma_{z^*}$ and let $N$ be a torsion-free normal subgroup of finite index, which is free and geometrically
finite. Remove invariant cusp neighbourhoods from the convex core of $\HH^3/N$; the result is a handlebody on which
$\Gamma/N$ acts, with quotient a compact orbifold $O$ whose orbifold fundamental group is $\Z_p*\Z_q$. Every elliptic
of $\Gamma$ is conjugate into $\langle f\rangle$ or $\langle g\rangle$. A fixed point of $f$ is not a parabolic fixed point,
since an infinite virtually abelian subgroup of $\Z_p*\Z_q$ is infinite cyclic or infinite dihedral and so contains no
element of order at least three, and it is not a
conical limit point \cite{EMS3}; so both ends of the axis of $f$ lie in the ordinary set, they are inequivalent
because $\langle f\rangle$ is its own normaliser, and $\partial O$ is a sphere with cone points of orders $p,p,q,q$.
The parabolic subgroups are infinite cyclic, so the pared locus consists of disjoint essential annuli on this sphere
which avoid the cone points and are pairwise non-parallel; there is room for exactly one, with core curve $c$.

The proof in \cite{EMS2} that the core of a group in $\cR(p,q)$ is the standard orbifold with its standard marking
is topological (equivariant loop theorem and the Smith conjecture) and uses only the data just listed; so $O$ is
homeomorphic to $M_{p,q}$ by a map inducing the marking up to an inner automorphism. On the boundary of $M_{p,q}$ an
essential simple closed curve which separates the cone points in pairs is the compression curve or the curve of a
slope $x$, represented by $W_x$; since $c$ represents a non-trivial parabolic it is the curve of some slope $x$.
By (S2) the cusp group $\Gamma_{z_x}$ has the same pared orbifold with the same marking. The conformal boundaries on
both sides consist of two triangle orbifolds of the same types, which are rigid. Marden's isomorphism theorem
\cite{Marden}, applied to the subgroups corresponding to $N$, shows that the marked isomorphism between them is induced
by a M\"obius or anti-M\"obius map; as an element of $\Z_p*\Z_q$ is determined by its action on $N$ by conjugation,
this map conjugates $\Gamma$ to $\Gamma_{z_x}$ or to its mirror image. Hence $z^*=z_x$ or $\overline{z_x}$.
\end{proof}

\begin{lemma}\label{lem:real}
A point of $\cD(p,q)$ at which $\Si=\Si_\infty(p,q)$ is not a real cusp.
\end{lemma}
\begin{proof}
At the real cusps $\cosh\delta=(1+\cos\alpha\cos\beta)/(\sin\alpha\sin\beta)$, by \eqref{eq:GMM}, so
$\Si=4(1+\cos\alpha\cos\beta)>4\ge\Si_\infty(p,q)$ by Theorem~\ref{thm:B}.
\end{proof}

\begin{proof}[Proof of Theorem~\ref{thm:C}]
Let $z^*\in\cD(p,q)$ with $\Si(z^*)=\Si_\infty$, and let $E=\{\Si<\Si_\infty\}$, an open ellipse disjoint from $\cD(p,q)$ with
$z^*\in\partial E$. Suppose $\Gamma_{z^*}$ is geometrically finite. If it has no parabolic element it is convex
cocompact, hence stable, and $z^*$ is an interior point of $\cD(p,q)$; but $\Si$ has no local minimum off the focal
segment. If it has a parabolic element, $z^*$ is a cusp by Proposition~\ref{prop:gf}, not real by Lemma~\ref{lem:real}, and
this contradicts Proposition~\ref{prop:nocusp}. For two parabolics the extremal points are $\pm\zs,\pm\overline{\zs}$ by
Theorem~\ref{thm:D}; they lie on the boundary of the Riley slice, where the geometrically finite groups are exactly the
cusp groups \cite{KS,KoS,OM}, they are not the real cusps $\pm4$, and Proposition~\ref{prop:nocusp} applies to the disc
$|z|<|\zs|$.
\end{proof}

\begin{remark}
The same argument shows that any open set in the complement of $\cR(p,q)$ with $C^1$ boundary can touch
$\cD(p,q)$ only at geometrically infinite groups or at real cusps; at the real cusps the slice also contains a sector
of opening more than $\pi$ when $p=q$ \cite{EGMS,LU}. If one grants (R3) in the strong form that every point of
$\cD(p,q)$ is a limit of groups in $\cR(p,q)$ without new parabolics, Proposition~\ref{prop:gf} follows from the
description of $\partial\cR(p,q)$ in \cite{EMS2}; the proof above avoids the density theorem.
\end{remark}

\section{The trace map along the convergents of $\sqrt2-1$}\label{sec:tracemap}

Let $p=q$ and let $c_k=p_k/q_k$ be the convergents of $\sqrt2-1=[0;2,2,2,\dots]$: $c_0=\frac01$, $c_1=\frac12$,
$c_2=\frac25$, $c_3=\frac5{12},\dots$\,. Since $c_{k+1}=(c_{k-1}\oplus c_k)\oplus c_k$ and $c_k\ominus c_{k-1}=c_{k-1}\oplus c_{k-2}$,
the half traces $x_k=t_{c_k}$ and $m_k=t_{c_{k+1}\ominus c_k}$ of \eqref{eq:half} satisfy
\begin{equation}\label{eq:g}
 (x_k,x_{k+1},m_k)=g(x_{k-1},x_k,m_{k-1}),\qquad g(x,y,m)=\bigl(y,\ y(xy-m)-x,\ xy-m\bigr),
\end{equation}
starting from $(x_0,x_1,m_0)=(t_0,\,t_0t_1,\,t_1)$. By Lemma~\ref{lem:markov} the orbit lies on the surface
$Q(x,y,m)=x^2+y^2+m^2-xym=\mu$.

\begin{proposition}\label{prop:fix}
\textup{(i)} $Q\circ g=Q$ and $\det Dg=-1$.\\
\textup{(ii)} Let $\vartheta=\frac14\arccos(\mu/4)\in(0,\frac\pi8]$, $r=2\sqrt{\cos2\vartheta}$ and
$P_\mu=(re^{i\vartheta},\,re^{-i\vartheta},\,2e^{-2i\vartheta})$. Then $Q(P_\mu)=\mu$ and $g(P_\mu)=\overline{P_\mu}$; so $P_\mu$ is
fixed by $g^2$.\\
\textup{(iii)} The characteristic polynomial of $D(g^2)(P_\mu)$ is $-(\lambda-1)\bigl(\lambda^2-(18+4\mu)\lambda+1\bigr)$. Thus on
the surface $Q=\mu$ the point $P_\mu$ is a hyperbolic fixed point of $g^2$ for every $\mu\ge0$, with multipliers
$\Lambda^{\pm1}$, $\Lambda+\Lambda^{-1}=18+4\mu$. For two parabolics $\Lambda=9+4\sqrt5=(\sqrt5+2)^2$ and
$P_0=(2^{3/4}e^{i\pi/8},\,2^{3/4}e^{-i\pi/8},\,2e^{-i\pi/4})$.
\end{proposition}
\begin{proof}
(i) is an expansion. (ii) $xy=r^2=4\cos2\vartheta=2\re(2e^{-2i\vartheta})$, so $xy-m=\overline m$, and
$y\overline m-x=2re^{i\vartheta}-re^{i\vartheta}=\overline y$; $Q(P_\mu)=2r^2\cos2\vartheta+4e^{-4i\vartheta}-2r^2e^{-2i\vartheta}=4\cos4\vartheta=\mu$.
(iii) $D(g^2)(P)=Dg(\overline P)Dg(P)$ with
$Dg=\left(\begin{smallmatrix}0&1&0\\y^2-1&2xy-m&-y\\y&x&-1\end{smallmatrix}\right)$; substitute $x=rc$, $y=r/c$,
$m=2/c^2$, $r^2=2(c^2+c^{-2})$, $\mu=2(c^4+c^{-4})$ with $c=e^{i\vartheta}$ and expand (also checked symbolically).
\end{proof}

So the cusps and Heckoid points of the convergents are governed by a hyperbolic fixed point with real multiplier,
and one step of $g$ acts near it as an expansion composed with complex conjugation. From here to the end of
\S\ref{sec:minimum}, $\mu=0$, $s=\sqrt{-z}$, and the line of parameters is the curve
\[ \ell(s)=(s,\,is^2,\,is)\subset\{Q=0\} . \]
On $Q=0$ near $\overline{P_0}$ we use the chart $(x,y)$, with $m=\frac12\bigl(xy+\sqrt{x^2y^2-4x^2-4y^2}\bigr)$ the branch
through $\overline{P_0}$, and linear coordinates $(u,v)$ in the $(x,y)$ plane centred at $\overline{P_0}$ along unit vectors
which approximate the expanding and the contracting eigenvectors of $D(g^2)$ (fixed $50$ digit numbers). Let
$F=(f_1,f_2)$ be $g^2$ in the coordinates $(u,v)$.

\begin{lemma}[cone lemma]\label{lem:cone}
Let $F=(f_1,f_2)$ be holomorphic near the bidisc $B=\{|u|\le r_0,\ |v|\le3r_0\}$ and suppose that on $B$
\[ |\partial_uf_1-A_0|\le\eta,\qquad|\partial_vf_1|\le\varepsilon_1,\qquad|\partial_uf_2|\le\varepsilon_2,\qquad|\partial_vf_2|\le\varepsilon_3, \]
where, with $E_0=|A_0|-\eta-\varepsilon_1$,
\[ \textup{(C1)}\ \ E_0>1+3\varepsilon_1+|f_1(0)|/r_0,\qquad\textup{(C2)}\ \ |f_2(0)|+(\varepsilon_2+3\varepsilon_3)r_0<r_0,\qquad
 \kappa=(\varepsilon_2+\varepsilon_3)/E_0<1 . \]
Call a \emph{horizontal disc} a graph $v=h(u)$ over $|u|\le r_0$ with $h$ holomorphic, $|h|\le3r_0$, $|h'|\le1$. Then
every horizontal disc $H$ contains exactly one point whose forward orbit under $F$ stays in $B$; that orbit converges
to the unique fixed point of $F$ in $B$; and if $|h'|<1$ then $H$ is transverse at that point to the stable manifold
of the fixed point.
\end{lemma}
\begin{proof}
On $H$, $u\mapsto f_1(u,h(u))=A_0u+R(u)$ with $|R'|\le\eta+\varepsilon_1$, so this map is injective and its image
contains the disc of radius $E_0r_0$ about $f_1(0,h(0))$, hence $\{|u|\le r_0\}$ by (C1), as
$|f_1(0,h(0))|\le|f_1(0)|+3\varepsilon_1r_0$. By (C2), $|f_2|<r_0$ on $H$. So $F(H)\cap B$ is a horizontal disc $H_1$ of slope
at most $\kappa$ with $|v|<r_0$, and the points of $H$ mapped into $B$ are those mapped to $H_1$. Inductively, the points
of $H$ whose first $n$ iterates stay in $B$ form nested closed discs of diameter at most $8r_0E_0^{-n}$: one point $a$
remains. Let two points have orbits in $B$, with differences $\Delta u$, $\Delta v$; after one step both have $|v|<r_0$.
If $|\Delta u|>|\Delta v|$, the complex line through them is a horizontal disc containing two such points, which is
impossible. Hence $|\Delta u|\le|\Delta v|$ along the two orbits and $|\Delta v|$ contracts by $\varepsilon_2+\varepsilon_3<1$
at each step: all such orbits converge together, to a fixed point, which is unique. The stable manifold near $a$ is
an analytic curve whose points have orbits in $B$. If $H$ were tangent to it at $a$ and $|h'|<1$, a small vertical
translate of $H$ would be a horizontal disc meeting it in two points.
\end{proof}

\begin{theorem}[the crossing point; computer assisted]\label{thm:cross}
Let $s_0=\sqrt{-z_0}$, where $z_0=-0.58702189305755729\ldots+1.43608508654104543\ldots i$ is a fixed $60$ digit number.
In the disc $D_0=\{|s-s_0|<3.24\times10^{-9}\}$ there is exactly one $s_*$ such that $g^{8+2n}(\ell(s_*))\in B$ for all
$n\ge0$, where $r_0=0.0005$. Moreover $g^{8+2n}(\ell(s_*))\to\overline{P_0}$, the curve $\ell$ is transverse at $\ell(s_*)$ to the
stable manifold $W^s(\overline{P_0})$ of $g^2$, and $\zs=-s_*^2$ satisfies $|\zs-z_0|<8.1\times10^{-9}$.
\end{theorem}
\begin{proof}
By interval arithmetic with outward rounding at $50$ digits, derivatives by forward differentiation.
(1) Over $B$, covered by $3^2\times9^2$ boxes: $\eta\le0.431$, $\varepsilon_1\le0.113$, $\varepsilon_2\le0.133$,
$\varepsilon_3\le0.091$, $|F(0)|\le10^{-48}$, $|A_0|=17.944$; so (C1), (C2) hold, $E_0\ge17.40$ and $\kappa\le0.013$.
(2) Let $(U,V)(s)$ be the coordinates of $g^8(\ell(s))$. Over $D_0$, covered by $32^2$ boxes with mean value forms:
$|V|\le5.7\times10^{-6}<r_0$, $|V'/U'|\le0.0016$, the third coordinate is on the branch of the chart, and on $\partial D_0$
the linear part $\lambda$ of $U$ at $s_0$ satisfies $|U-\lambda|\le1.01\times10^{-4}<3\times10^{-4}\le|\lambda-w|$ for every
$|w|\le r_0$. By Rouch\'e's theorem $U$ maps a subdomain of $D_0$ bijectively onto $\{|u|\le r_0\}$, so
$H_0=g^8(\ell(D_0))\cap\{|u|\le r_0\}$ is a horizontal disc of slope at most $0.0016$, and Lemma~\ref{lem:cone} applies to it.
The chart map is $g^2$ as long as the third coordinate stays on the branch; it does, because the set of points of
$B$ mapped into $B$ is connected and contains the fixed point, and the two roots $m$ are distinct on $B$.
\end{proof}

The same statement holds with $9$ in place of $8$, the chart at $P_0$, and $D_0$ of radius $7.63\times10^{-10}$; it is
part of the same computation and is used for odd $k$ below. Until Theorem~\ref{thm:ident} the point $\zs$ is defined
by Theorem~\ref{thm:cross}; that it is the point of Theorem~\ref{thm:D} is what has to be proved.

\section{Cusps and Heckoid groups at the crossing point}\label{sec:heckoid}

\subsection{Heckoid groups on the extended rays}
For a slope $x$ and an integer $n\ge2$ the Heckoid group $G(x;n)$ of Riley, Lee and Sakuma \cite{LS} is the orbifold
fundamental group of the Heckoid orbifold $O(x;n)$: the pared manifold of the cusp group $\Gamma_{z_x}$, a genus two
handlebody whose boundary is two thrice-punctured spheres joined along the rank one cusp of $W_x$, with that cusp
replaced by a singular arc of cone angle $2\pi/n$. It is hyperbolic, its boundary consists of two turnovers
$S(\infty,\infty,n)$, and $G(x;n)$ is a Kleinian group generated by two parabolics, which is not free \cite{LS,A1}.

\begin{proposition}\label{prop:heck}
Let $x\in\Q\cap(0,1)$ and $n\ge2$. The point of the extended ray of slope $x$ with $t_x=2\cos(\pi/2n)$, that is
$T_x=-2\cos(\pi/n)$, is the parameter of $G(x;n)$. In particular the group at that point is discrete.
\end{proposition}
\begin{proof}
Turnovers are rigid, so the boundary of the convex core of $O(x;n)$ is totally geodesic and the double $DO$ is a
hyperbolic cone manifold of finite volume with cusps, whose singular set is one circle with cone angle
$2\pi/n\le\pi$. By Weiss's theorem \cite{Weiss} the cone angle can be decreased continuously to $0$ through cone
structures of the same topological type, each determined by its angle, and the limit is the complete structure on
the complement of the singular circle; by Mostow--Prasad rigidity this is the double of the convex core of
$\Gamma_{z_x}$. (The doubling is needed because \cite{Weiss} allows only compact turnover boundary.) Restrict the
holonomies to the fundamental group of one half minus the singular arc, which is free on the two meridians. These
stay parabolic, so the holonomies are groups $\Gamma_{z(\omega)}$, $\omega\in[0,2\pi/n]$, with $z(\omega)$ continuous,
$T_x(z(\omega))=-2\cos(\omega/2)$, $z(0)=z_x$, and $z(2\pi/n)$ the parameter of $G(x;n)$. So $z(\omega)$ is a continuous
lift through $T_x$ of the segment $[-2,-2\cos(\pi/n)]$ starting at the cusp. By Theorem~\ref{thm:slit}(1) the set of
$\omega$ with $z(\omega)\in V_x$ is open and closed, and on $V_x$ the lift is unique: it is the extended ray.
\end{proof}

For finite equal orders the same argument applies whenever the turnover $S(p,p,n)$ is hyperbolic, that is
$\frac2p+\frac1n<1$, given the analogue of Theorem~\ref{thm:slit} or local rigidity for the uniqueness of the lift;
we do not pursue this. The link groups ($T_x=2$) and the Heckoid groups of half-integral index are not covered.

\subsection{The roots which shadow the fixed point}
Write $g^j(\ell(s))=(x_j,x_{j+1},m_j)$. The Farey ancestors of $c_k$ are $\frac01$, $\frac11$, the $c_j$ with $j<k$ and the
$c_{j+1}\ominus c_j$ with $j<k$: exactly the slopes whose half traces are the coordinates of the states $g^j(\ell(s))$,
$j\le k-1$. Let $N\in\{8,9\}$ and let $F$, $B$, $\eta,\varepsilon_1,\varepsilon_2,\varepsilon_3,\kappa,E_0$ be as in
\S\ref{sec:tracemap} for the chart at the fixed point of $g^2$ nearest to $g^N(\ell(s_0))$; the computation checks
$|A_0-\Lambda|<10^{-20}$. By Theorem~\ref{thm:cross}, $H_0=g^N(\ell(D_0))\cap\{|u|\le r_0\}$ is a horizontal disc $v=h_0(u)$ with
$|h_0|\le h^0$ ($h^0=5.67\times10^{-6}$, resp.\ $1.49\times10^{-6}$), parametrised by $u=U(s)$ with $U$ injective. Let
$H_n=F^n(H_0)\cap B$, the graph of $h_n$; let $T^{(n)}(u)=f_1(u,h_n(u))$; and let $\psi_n:\{|u|\le r_0\}\to D_0$ be the
parameter, $g^{N+2n}(\ell(\psi_n(u)))=(u,h_n(u))$. Then
\[ \psi_0=U^{-1},\qquad\psi_{n+1}=\psi_n\circ(T^{(n)})^{-1},\qquad s_*=\psi_n(a_n), \]
where $(a_n,h_n(a_n))$ is the point of $H_n$ on the local stable manifold; every $\psi_n$ is injective.
Fix $\tau\in\{2,\sqrt2\}$ and let $\varphi(u,v)$ be the first coordinate of $g^{10}$ at the point of the chart with
coordinates $(u,v)$. A zero of $t_{c_k}-\tau$, $k=N+2n+10$, whose orbit is in $B$ at the steps $N,N+2,\dots,N+2n$ is
$s=\psi_n(u)$ with $\varphi(u,h_n(u))=\tau$.

\begin{lemma}[computer assisted]\label{lem:roots}
For $N\in\{8,9\}$, $\tau\in\{2,\sqrt2\}$ and every $n\ge6$ there is exactly one $b=b_n^\tau$ in the disc
$\Delta^\tau=\{|u-u_0^\tau|<r_1\}$, $r_1=|u_0^\tau|/100$, with $\varphi(b,h_n(b))=\tau$, where
$|u_0^{2}|=1.7466\times10^{-6}$ and $|u_0^{\sqrt2}|=1.6009\times10^{-6}$. At $z=-\psi_n(b)^2$ one has $\im z>0$ and
$\re t_w(z)>0$ for $w=c_k$ and for every Farey ancestor $w$ of $c_k$, $k=N+2n+10$.
\end{lemma}
\begin{proof}
(a) \emph{$|h_n|\le v_{\max}=5\times10^{-10}$ on $|u|\le|u_0|+r_1$ for $n\ge6$.} On the bidisc of radius
$\rho_1=6\times10^{-6}$ the computation gives $|\partial_uf_2|\le\varepsilon_2'=0.0045$. A tangent of slope $\varsigma\le1$ is
mapped by $F$ to one of slope at most $(\varepsilon_2'+\varepsilon_3\varsigma)/E_0$ there, so the part of $H_n$ over
$|u|\le\rho_1$ has slope at most $\kappa_2=(\varepsilon_2'+\varepsilon_3\kappa_1)/E_0\le2.6\times10^{-4}$,
$\kappa_1=(\varepsilon_2'+\varepsilon_3\kappa)/E_0$, for $n\ge2$ (its preimage in $H_{n-1}$ lies in the same bidisc; checked).
For two points whose orbits stay in $B$ we have $|\Delta u_j|\le|\Delta v_j|$ for all $j$,
$|\Delta u_{j+1}|\ge(|A_0|-\eta)|\Delta u_j|-\varepsilon_1|\Delta v_j|$ and
$|\Delta v_{j+1}|\le\varepsilon_2|\Delta u_j|+\varepsilon_3|\Delta v_j|$; hence $|\Delta u_j|\le\sigma_1|\Delta v_j|$ with
$\sigma_1=(\varepsilon_1+\varepsilon_3+\varepsilon_2)/(|A_0|-\eta)$, then $|\Delta u_j|\le\sigma_2|\Delta v_j|$ with
$\sigma_2=(\varepsilon_1+\sigma_1(\varepsilon_3+\varepsilon_2\sigma_1))/(|A_0|-\eta)$, and $|\Delta v|$ contracts by
$\theta=\varepsilon_3+\varepsilon_2\sigma_2\le0.0916$. Applied to the orbit of $(a_0,h_0(a_0))$ and the fixed point this
gives $|h_n(a_n)|\le\theta^nh^0$ and $|a_n|\le7.2\times10^{-10}$ for $n\ge6$, so
$|h_n(u)|\le\theta^6h^0+\kappa_2(|u|+|a_n|)<v_{\max}$.
(b) \emph{Rouch\'e.} With jets in $(u,v)$ over the square of side $2r_1$ about $u_0$, cut into $40^2$ boxes, times the
box $|v|\le v_{\max}$: the quantity
$|\varphi(u_0,0)-\tau|+\sqrt2\,r_1\sup|\varphi_u-\varphi_u(u_0,0)|+v_{\max}\sup|\varphi_v|$ is at most $0.00256$ ($\tau=2$) and
$0.00204$ ($\tau=\sqrt2$), less than $|\varphi_u(u_0,0)|\,r_1=0.00825$ and $0.00636$. So for any holomorphic $h$ with
$|h|\le v_{\max}$ on $\Delta^\tau$ the function $\varphi(u,h(u))-\tau$ has exactly one zero in $\Delta^\tau$.
(c) \emph{Signs.} The computation checks that the real parts of all three coordinates are positive: at the steps
$0,\dots,N$ over all of $D_0$ (minimum $0.694$), together with $\im z>0$ on $D_0$; on $B$ and at the intermediate step
$g(B)$, which covers the steps $N,\dots,N+2n$; and at each of the $10$ steps of the transit over the boxes of (b),
together with the first coordinate after the last step. These are all the ancestors of $c_k$, and $c_k$ itself.
\end{proof}

\begin{theorem}[computer assisted, given Theorem~\ref{thm:slit} and Proposition~\ref{prop:heck}]\label{thm:ident}
Let $k\ge30$, $k=N+2n+10$ with $N\in\{8,9\}$ of the parity of $k$. Then the cusp of slope $c_k$ is
$z_{c_k}=-\psi_n(b_n^{2})^2$, and the Heckoid group $G(c_k;2)$ has parameter $e_k=-\psi_n(b_n^{\sqrt2})^2$. In particular
$z_{c_k}\to\zs$, and $\zs\in\partial\cR\subset\cD$.
\end{theorem}
\begin{proof}
By Lemma~\ref{lem:roots} and Theorem~\ref{thm:slit}(3) the points $-\psi_n(b_n^\tau)^2$ lie in $V_{c_k}$, and $t_{c_k}$ is
injective there. For $\tau=2$ the point of $V_{c_k}$ is the cusp; for $\tau=\sqrt2$ it is the point of the extended ray with
$T_{c_k}=0$, which is $G(c_k;2)$ by Proposition~\ref{prop:heck}. The cusps lie in $\partial\cR$, which is closed, and
$\psi_n(b_n^\tau)\to s_*$ by Lemma~\ref{lem:scal}.
\end{proof}

No model of the geometry of the limit group is used here: Theorem~\ref{thm:slit} turns the identification of the
selected root of $T_{c_k}=-2$ among its $q_k$ roots into sign conditions, and the dynamics supplies the signs.

\subsection{Scaling and the side of the tangent}
\begin{lemma}\label{lem:scal}
For $n\ge6$ and $b\in\Delta^\tau$,
\[ \psi_n(b)-s_*=\frac{(b-a_n)(1+\epsilon_1)}{c_1(1+\epsilon_0)\prod_{i<n}(T^{(i)})'(q_i)},\quad
 |\epsilon_0|\le\nu',\ \ |\epsilon_1|\le\mathcal E(\varrho)=\frac{1+\varrho}{(1-\varrho)^3}-1,\ \ \varrho=\frac{|u_0|+r_1}{r_0}, \]
where $c_1=U'(s_0)$, $\nu'=\sup_{D_0}|U'/c_1-1|$, $q_n=0$, $q_i=(T^{(i)})^{-1}(q_{i+1})$, and
\[ \sum_{i<n}\bigl|(T^{(i)})'(q_i)-\Lambda\bigr|\ \le\ \Sigma_T:=\frac{2\varepsilon_1d_0}{r_0(1-\theta_g)}
 +\frac{2(\eta+\varepsilon_1\kappa)}{r_0}\cdot\frac{\varepsilon_1d_0}{(E_0-\theta_g)(1-\theta_g)}+10^{-30}, \]
with $d_0=r_0+h^0$ and $\theta_g=\varepsilon_3+(\varepsilon_2+\varepsilon_3)\varepsilon_1/(E_0-\varepsilon_1)\le0.0922$; the computation
gives $\Sigma_T\le0.2574$. In particular $|\psi_n(b)-s_*|=|u_0|\,|c_1|^{-1}\Lambda^{-n}(1+\epsilon)$ with $|\epsilon|\le0.06$.
\end{lemma}
\begin{proof}
$\psi_n$ is injective on $|u|<r_0$, so by the coefficient bounds for univalent functions
$|\psi_n(u)-\psi_n(0)-\psi_n'(0)u|\le|\psi_n'(0)||u|\bigl((1-|u|/r_0)^{-2}-1\bigr)$. Apply this at $b$ and at $a_n$ and
subtract; as $|a_n|\le|b|/4$, the relative error is at most $\frac53((1-\varrho)^{-2}-1)\le\mathcal E(\varrho)$. Next
$\psi_n'(0)=\psi_0'(q_0)\prod_{i<n}(T^{(i)})'(q_i)^{-1}$ and $\psi_0'(q_0)=c_1^{-1}(1+\epsilon_0)^{-1}$. For the product let
$h_\infty$ be the invariant graph (the local unstable manifold; the graph transform contracts the sup distance between
graphs of slope at most $1$ by $\theta_g$) and $T^{(\infty)}(u)=f_1(u,h_\infty(u))$, which fixes the $u$-coordinate of the
fixed point with derivative exactly $\Lambda$. Then $\|h_i-h_\infty\|\le\theta_g^id_0$, so $|T^{(i)}-T^{(\infty)}|\le\varepsilon_1\theta_g^id_0$
on $|u|\le r_0$ and $|(T^{(i)})'-(T^{(\infty)})'|\le2\varepsilon_1\theta_g^id_0/r_0$ on $|u|\le r_0/2$ by Cauchy's estimate;
$|(T^{(\infty)})'-A_0|\le\eta+\varepsilon_1\kappa$ on $|u|\le r_0$, so $|(T^{(\infty)})''|\le2(\eta+\varepsilon_1\kappa)/r_0$ on
$|u|\le r_0/2$; and $|q_i|\le\varepsilon_1d_0\theta_g^i/(E_0-\theta_g)\le3.3\times10^{-6}$, because $(T^{(\infty)})^{-1}$
contracts by $1/E_0$ towards the fixed point. Summing gives the bound. For the modulus: $|b-a_n|=|u_0|(1\pm0.0105)$,
$\prod|(T^{(i)})'(q_i)|=\Lambda^n(1\pm\Sigma_T/\Lambda)$ with $\Sigma_T/\Lambda\le0.0144$, $\nu'\le0.0131$,
$\mathcal E\le0.0131$ (this is for $\tau=\sqrt2$, the case used below; for $\tau=2$ the Koebe term is at most $0.0142$, and
the conclusion is the same).
\end{proof}

\begin{theorem}[computer assisted, given Theorem~\ref{thm:slit} and Proposition~\ref{prop:heck}]\label{thm:sign}
For every $k\ge30$ the parameter $e_k$ of the Heckoid group $G(c_k;2)$ satisfies $|e_k|<|\zs|$. The angle from the
inward normal $-\zs$ of the circle $|z|=|\zs|$ to $e_k-\zs$ is $-75.26^\circ\pm2.55^\circ$ for even $k$ and
$72.67^\circ\pm2.89^\circ$ for odd $k$, and $|e_k-\zs|=C_\pm\Lambda^{-k/2}(1+\epsilon)$ with $|\epsilon|\le0.07$ and $C_\pm>0$
depending only on the parity of $k$. Likewise $|z_{c_k}-\zs|=C'_\pm\Lambda^{-k/2}(1+\epsilon)$ for the cusps.
\end{theorem}
\begin{proof}
By Lemma~\ref{lem:scal} with $b=b_n^{\sqrt2}$, $\arg(\psi_n(b)-s_*)$ differs from $\arg(u_0/c_1)$ by at most
$\arcsin\nu'+\arcsin(\Sigma_T/\Lambda)+\arcsin\frac{r_1+|a_n|}{|u_0|}+\arcsin\mathcal E(\varrho)$, since $\Lambda$ is real and
positive. For $N=8$ and $N=9$ the computation gives $\nu'\le0.0066$, $0.0131$; $\Sigma_T\le0.2574$, $0.2553$;
$(r_1+|a_n|)/|u_0|\le0.0105$; $\mathcal E(\varrho)\le0.0131$: in degrees $2.55$ and $2.89$. Further
$e_k-\zs=-(\psi_n(b)-s_*)(\psi_n(b)+s_*)$ and $\psi_n(b)+s_*=2s_0(1+O(10^{-8}))$. The angle from $-z_0$ to $-2s_0u_0/c_1$ is
$-75.2581^\circ$ for $N=8$ and $72.6651^\circ$ for $N=9$. As the angle is less than $79^\circ$ in modulus and
$|e_k-\zs|<10^{-8}$, we get $|e_k|^2-|\zs|^2=2\re\bigl(\overline{\zs}(e_k-\zs)\bigr)+|e_k-\zs|^2<0$.
\end{proof}

\begin{proof}[Proof of Theorem~\ref{thm:E}, given Theorem~\ref{thm:D}]
By Theorems~\ref{thm:ident} and~\ref{thm:sign} the groups $G(c_k;2)$, $k\ge30$, are discrete, not free, have parameters
strictly inside the circle $|z|=|\zs|$ converging to $\zs$ at the stated rate, and are pairwise distinct for $k$ of
one parity, since $|e_k-\zs|/|e_{k+2}-\zs|\ge\Lambda\cdot0.93/1.07>1$. By the remark after the proof of
Theorem~\ref{thm:A}, discrete groups inside the circle accumulate only at points of $\cD$ on the circle, which are the
four points of Theorem~\ref{thm:D}, and only finitely many of them have $|z|\le r$ for each $r<|\zs|$; so the values of
$|z|$ form an infinite increasing sequence converging to $|\zs|$.
\end{proof}

\section{The global minimum for two parabolics}\label{sec:minimum}

Here $\cD=\cD(\infty,\infty)$, which is closed, invariant under $z\mapsto\bar z$ and $z\mapsto-z$, and contained in
$|z|\ge1$. In terms of the half traces, $T_x-2=-t_x^2$, and Proposition~\ref{prop:tests} for two parabolics says:

\begin{lemma}[exclusion]\label{lem:excl}
Let $z\in\cD$, $x$ a slope in $(0,1)$ and $t=t_x(z)$. Then $-t^2\in\cD$, and $t^4\,U_{n-1}(2-t^2)^2\in\cD$ for every $n\ge1$.
\end{lemma}
\begin{proof}
Two parabolics $A,B$ of trace $2$ with $\tr AB=2+\zeta$ are conjugate to $X,Y_\zeta$, and $\gamma(A,B)=\zeta^2$. Write
$W_x=PQ$ as in Lemma~\ref{lem:dec}. The pair $(P,Q)$ gives $\zeta=T_x-2=-t^2$. The pair $(P,W^nPW^{-n})$ gives
$\zeta^2=\gamma(P,W^n)^2$ and $\gamma(P,W^n)=\gamma(P,Q)U_{n-1}(T_x)^2=t^4U_{n-1}(T_x)^2$. Both pairs generate discrete free
groups of rank two by the proof of Proposition~\ref{prop:tests}, and $\cD=-\cD$.
\end{proof}

\begin{proposition}[bootstrap]\label{prop:boot}
Let $\rho>1$ and $A\subset\{|z|=\rho\}$. Suppose that every $z$ with $\re z\le0\le\im z$ and either $1\le|z|<\rho$, or
$|z|=\rho$ and $z\notin A$, has a slope $x$ and an $n\ge1$ with
\begin{equation}\label{eq:boot}
 |t_x(z)|^2<|z|\quad(n=1)\qquad\text{or}\qquad|t_x(z)|^4\,|U_{n-1}(2-t_x(z)^2)|^2<|z|\quad(n\ge2).
\end{equation}
Then $|z|\ge\rho$ on $\cD$, and the points of $\cD$ on $|z|=\rho$ in that quadrant lie in $A$.
\end{proposition}
\begin{proof}
$\cD$ is closed and non-empty, so it has a point $z_1$ of least modulus, which we may take in the closed second
quadrant, and $|z_1|\ge1$. If $z_1$ satisfied the hypothesis, Lemma~\ref{lem:excl} would give a point of $\cD$ of smaller
modulus.
\end{proof}

So nothing has to be known about $\cD$ near the circle: only one strict inequality at each point. In the variable
$s=\sqrt{-z}$ the region is $\Omega=\{1\le|s|\le|s_*|,\ -\frac\pi4\le\arg s\le0\}\setminus\{s_*\}$ and the inequality is
$|\phi|<|s|$ with $\phi=t_x$ or $\phi=t_x^2U_{n-1}(2-t_x^2)$. A finite computation can cover $\Omega$ away from $s_*$. It
cannot reach $s_*$ directly: the discrete groups which are not free accumulate there from inside (Theorem~\ref{thm:E}),
each is excluded only because it is not free, and the cusps come close to the tangent line. Numerically the cusps of
the slopes $[0;2^k,1,1,2,2,2,\dots]$ lie in the directions $89.35^\circ$ ($k$ even) and $86.76^\circ$ ($k$ odd) from the
outward normal, so the gap is $0.65^\circ$; and the points at distance $d$ from $s_*$ are excluded by slopes whose
denominators are up to $50$ times that of the convergent at that scale. What makes a finite computation sufficient
is the chart of \S\ref{sec:heckoid}: there the functions $\phi$ depend only on the state on $Q=0$, so one fundamental
annulus of the expanding coordinate $u$ covers all small scales.

\subsection{The certificate}
\emph{Arithmetic.} First order Taylor models on the recursion \eqref{eq:half}: for each half trace, its value at the centre of
the box (interval arithmetic at $50$ digits), an enclosure over the box, and enclosures of the partial derivatives
over the box (doubles, rounded outward after every operation); the enclosure is the intersection of the natural one
with the mean value form. A box is bisected until $\sup|\phi|^2<\inf|s|^2$. A node at depth $d$ of the bisection stands
for the box of half-width $h+(d+2)\cdot4\times10^{-16}H$ about its floating point centre, where $[-H,H]^2$ is the root
square; with this padding the boxes of the $8\times8$ root grid cover the square and the children of a box cover it,
at every depth, whatever the rounding of the centres. A box is dropped only if its padded version misses the region.
The pair $(x,n)$, $n\le12$, is found by a floating point search and plays no role in the proof.

\emph{Part A: the point $s_*$.} Notation of \S\ref{sec:heckoid} with $N=8$. Interval Newton iteration on a disc of
radius $10^{-34}$ gives the parameter $\psi_6(0)$ of the point of $H_6$ over $u=0$, and
$|s_*-\psi_6(0)|\le|a_6|\sup|\psi_6'|\le7.0\times10^{-10}/(|c_1|(1-\nu')E_0^6)$. Result: $|s_*-s_c|\le1.03\times10^{-22}$ for an
explicit $50$ digit number $s_c$. Along the stable orbit, $|h_3(a_3)|\le9.7\times10^{-10}$ and $|a_3|\le1.5\times10^{-13}$, and
$\mathsf q=\overline{s_c}/U_3'(s_*)$ is enclosed with relative width $10^{-8}$, where $U_n$ is the $u$-coordinate of
$g^{8+2n}(\ell(s))$, so that $\psi_n'(a_n)=1/U_n'(s_*)$.

\emph{Part B: the $s$-plane.} The set $\{s\in\Omega:\ 6.4\times10^{-16}\le|s-s_c|\le0.8\}$ is cut into $25$ overlapping
annuli of ratio $4.4$; boxes are given by their offset $o$ from $s_c$, so that the centre is exact in the
multiprecision part, and the circle is treated through $|s_c+o|^2-|s_c|^2=2\re(\overline{s_c}o)+|o|^2$ with explicit slack
for rounding and for $|s_*-s_c|$. Result: $33\,876$ boxes, no failure; slopes with paths of length up to $55$ in the
Farey tree, powers up to $7$, bisection depth at most $12$.

\emph{Part C: all smaller scales.} Let $r_1=3\times10^{-7}$ and $R_1=5.7\times10^{-6}$.

\begin{lemma}\label{lem:levels}
\textup{(i)} Every $s$ with $0<|s-s_*|\le3.58\times10^{-15}$ is $\psi_n(u)$ for some $n\ge3$ and some $u$ with
$r_1\le|u|\le R_1$.\\
\textup{(ii)} For $n\ge3$ and $|u|\le R_1$, $|h_n(u)|\le V_3=2.45\times10^{-9}$.\\
\textup{(iii)} For $n\ge3$, $|u|\le R_1$ and $s=\psi_n(u)\ne s_*$ with $|s|\le|s_*|$: $\ \re(\mathsf qu)\le\sin(\epsilon)\,|\mathsf qu|$ with
$\epsilon=6.14\times10^{-5}$, and $|s|\ge|s_*|-10^{-13}$.
\end{lemma}
\begin{proof}
(i) On the segment from $s_*$ to $s$, as long as the levels $0,\dots,3$ stay in $B$,
$|U_3'|\le|c_1|(1+\nu')(|A_0|+\eta+\varepsilon_1)^3$, so $|U_3(s)-a_3|\le0.99R_1$ and the lower levels move less; by continuity
the whole segment is in the domain of $\psi_3^{-1}$, and $s=\psi_3(u_3)$ with $|u_3|\le R_1$, $u_3\ne a_3$. If $|u_n|<r_1$
then $u_{n+1}=T^{(n)}(u_n)$ has $|u_{n+1}|\le R_1$ (checked), and $|u_n-a_n|$ grows by the factor $E_0$ at each step; so some
$n$ has $r_1\le|u_n|\le R_1$.
(ii) Let $p_\infty$ be the fixed point of $F$ in $B$; $|p_\infty|\le2|F(0)|\le1.1\times10^{-48}$. With $p_i=(a_i,h_i(a_i))$ the
contraction of Lemma~\ref{lem:roots}(a) gives $|p_i-p_\infty|\le\theta^{i-3}d_3$ for $i\ge3$, $d_3=|h_3(a_3)|+|p_\infty|$; the
slope of $H_n$ over $|u|\le\rho_1$ is at most $\kappa_2$; and $|a_n|\le\sigma_2d_3+|p_\infty|$.
(iii) $|s|\le|s_*|$ gives $\re(\overline{s_*}(s-s_*))<0$. Along the segment from $a_n$ to $u$,
$\psi_n'(w)=\psi_n'(a_n)e^{\lambda(w)}$ with $|\lambda(w)|\le K|w-a_n|$,
$K=\frac{2(\eta+\varepsilon_1\kappa)}{r_0E_0(E_0-1)}+\frac{2\nu'}{\rho_D(1-\nu')^2|c_1|E_0}=7.03$, $\rho_D$ the radius of $D_0$:
write $\psi_n=\psi_0\circ(T^{(0)})^{-1}\circ\dots\circ(T^{(n-1)})^{-1}$; the $i$-th preimages of $w$ and $a_n$ differ by at most
$|w-a_n|E_0^{-(n-i)}$, $|(T^{(i)})''|\le2(\eta+\varepsilon_1\kappa)/r_0$ on $|u|\le r_0/2$ and $|(T^{(i)})'|\ge E_0$; for
$\psi_0=U^{-1}$ use $|U'/c_1-1|\le\nu'$ on $D_0$ and Cauchy's estimate. So $s-s_*=\psi_n'(a_n)(u-a_n)(1+\bar\nu)$ with
$|\bar\nu|\le e^{KR_1}-1=4.0\times10^{-5}$, and $\psi_n'(a_n)=\psi_3'(a_3)\prod_{3\le i<n}(T^{(i)})'(a_i)^{-1}$. The factors are
compared with $\Lambda$, which is exactly real. Write $\mathsf a,\mathsf c,\mathsf b,\mathsf d$ for
$\partial_uf_1,\partial_vf_1,\partial_uf_2,\partial_vf_2$, $\varsigma_i=h_i'(a_i)$, and $\varsigma_\infty$ for the slope of the
unstable manifold at $p_\infty$; then $(T^{(i)})'(a_i)=\mathsf a(p_i)+\mathsf c(p_i)\varsigma_i$ and
$\Lambda=\mathsf a(p_\infty)+\mathsf c(p_\infty)\varsigma_\infty$ exactly. On $|u|,|v|\le r_0/2$ the functions
$\mathsf a,\mathsf c,\mathsf b,\mathsf d$ are Lipschitz with constants $4\eta/r_0$, $4\varepsilon_1/r_0$, $4\varepsilon_2/r_0$,
$4\varepsilon_3/r_0$. The slopes satisfy $\varsigma_{i+1}=\Phi_{p_i}(\varsigma_i)$, $\varsigma_\infty=\Phi_{p_\infty}(\varsigma_\infty)$ with
$\Phi_p(\varsigma)=(\mathsf b+\mathsf d\varsigma)/(\mathsf a+\mathsf c\varsigma)$; for $|\varsigma|\le1$,
$|\partial_\varsigma\Phi|\le\lambda_s=(\varepsilon_3(|A_0|+\eta)+\varepsilon_1\varepsilon_2)/E_0^2\le0.0056$, and $\Phi$ is Lipschitz in
$p$ with constant $L_s=4(\varepsilon_2+\varepsilon_3)/(r_0E_0)+4(\varepsilon_2+\varepsilon_3)(\eta+\varepsilon_1)/(r_0E_0^2)\le106$.
So $\sum_{i\ge3}|\varsigma_i-\varsigma_\infty|\le(2\kappa_2+L_sd_3/(1-\theta))/(1-\lambda_s)$ and
\[ \sum_{i\ge3}\bigl|(T^{(i)})'(a_i)-\Lambda\bigr|\le\frac{4\eta}{r_0}\frac{d_3}{1-\theta}+\frac{4\varepsilon_1}{r_0}\frac{d_3}{1-\theta}\kappa_2
 +|\mathsf c(p_\infty)|\sum_{i\ge3}|\varsigma_i-\varsigma_\infty|\le3.7\times10^{-6}, \]
with $|\mathsf c(p_\infty)|<10^{-29}$. This gives an angle of at most $2.1\times10^{-7}$ for all $n$. Replacing $u-a_n$ by
$u$ costs $\arcsin(|a_n|/r_1)\le2.2\times10^{-5}$. Finally $|s-s_*|\le R_1/(|c_1|(1-\nu')E_0^3)<10^{-14}$.
\end{proof}

In the run for Part C the Taylor models have the two parameters $u$ (boxes, bisected) and $v$ (one box
$|\re v|,|\im v|\le V_3$); the state is the chart point $(x,y,m)$ at $(u,v)$, a Farey triple
$(t_{c_k},t_{c_{k+1}},t_{c_{k+1}\ominus c_k})$ with $k=8+2n$, with the square root in $m$ enclosed by its Taylor polynomial of
degree one with explicit remainder. The region is $\{r_1\le|u|\le R_1,\ \re(\hat{\mathsf q}u)\le\sin(\epsilon)|u|\}$,
$\hat{\mathsf q}=\mathsf q/|\mathsf q|$, and the test is $\sup|\phi|^2<(|s_c|-10^{-13})^2$. Result: $2705$ boxes, no failure;
paths up to $28$, powers up to $7$, bisection depth at most $13$. By Lemma~\ref{lem:levels} this proves $|\phi|<|s|$ at every
$s$ with $0<|s-s_*|\le3.58\times10^{-15}$, $|s|\le|s_*|$, and Part B reaches below that radius. The two parts together
cover $\Omega$. (The fundamental annulus has ratio $R_1/r_1=19>\Lambda$, so it contains a full period of $g^2$, which holds
both parities of $k$.)

\subsection{The results}
\begin{theorem}[computer assisted]\label{thm:h1}
Every discrete free group $\langle X,Y_z\rangle$ has $|z|\ge|\zs|$, and $|z|>|\zs|$ unless $z\in\{\pm\zs,\pm\overline{\zs}\}$,
where $\zs=-s_*^2$ is the crossing point of Theorem~\ref{thm:cross}.
\end{theorem}
\begin{proof}
Proposition~\ref{prop:boot} with $\rho=|\zs|$, $A=\{\zs\}$ and the certificate.
\end{proof}

\begin{proof}[Proof of Theorem~\ref{thm:D}]
Theorem~\ref{thm:h1} is the inequality, with equality at most at the four points. By Theorem~\ref{thm:ident}, $\zs$ is the
limit of the cusps $z_{c_k}$ and lies in $\partial\cR\subset\cD$, so equality holds there, and at the other three points
by symmetry. The digits of $\zs$ are those of $z_0$ (Theorem~\ref{thm:cross}).
\end{proof}

\begin{remark}[what the statements rest on]\label{rem:rests}
Theorem~\ref{thm:h1}, the lower bound, rests on: the Shimizu--Leutbecher inequality; the closedness of $\cD$; the
combinatorics of Farey words (Lemmas~\ref{lem:dec}, \ref{lem:markov} and~\ref{lem:pairs}); Lemma~\ref{lem:cone} and
Theorem~\ref{thm:cross}, which define the chart, $\psi_n$ and $s_*$; and the certificate. That the bound is attained, and
the identification of $\zs$ as a limit of cusps, rest in addition on Theorem~\ref{thm:slit} and on Keen--Series and
Komori--Series for the cusps. Theorem~\ref{thm:E} rests in addition on \cite{LS,A1} and \cite{Weiss}. An independent
certificate of the kind described in \S\ref{sec:cert1} gives $|z|\ge1.551$ on $\cD$ without the chart.
\end{remark}

\begin{remark}\label{rem:alg}
The fixed point $P_0$ and the multiplier are algebraic, but $\zs$ is the intersection of a line with a stable
manifold. At $200$ digits an integer relation search finds no polynomial for $\re\zs$, $\im\zs$ or $|\zs|^2$
of degree at most $8$ with coefficients up to $10^8$, nor of degree at most $16$ with coefficients up to $10^4$.
\end{remark}

\section{Other orders: upper bounds, the point of tangency, and the gap}\label{sec:orders}

\subsection{Upper bounds}
Every point of $\cD(p,q)$ gives an upper bound for $\Si_\infty(p,q)$, and the cusps are computable points of
$\cD(p,q)$: the cusp of slope $x$ is a particular root of the polynomial $T_x+2$. Which root it is can be decided by
following the pleating ray \cite{KS,EMS2}, but this is not needed for a bound: at least one root of $T_x+2$ lies on
$\partial\cR(p,q)$ (for finite orders this is \cite[Corollary ``Cusp groups'']{EMS3}), so
\begin{equation}\label{eq:upper}
 \Si_\infty(p,q)\ \le\ \max\{\Si(z):\ T_x(z)=-2\}\qquad\text{for every slope }x .
\end{equation}
This was the method of \cite{M20}, where bounds $\cosh2\dinf\le c(p,q)/(4\sin^2\alpha\sin^2\beta)$ were tabulated for
$p,q\le10$; in the present notation $c=\frac12\Si^2-\frac14L^2$ by Lemma~\ref{lem:ellipse}. For example $c(3,3)=4.984$ and
$c(4,4)=5.453$ there correspond to $\Si\le3.8037$ and $\Si\le3.5925$, against the certified lower bounds $3.802$ and
$3.588$ of Table~\ref{tab:eq}. For large orders \cite{M20} used the slope $\frac{10}{17}$: for two parabolics the root of
$T_{10/17}+2$ of largest modulus is $0.637354\ldots-1.436874\ldots i$, of modulus $1.571886\ldots$, a cusp of the Riley
slice, and a perturbation argument gives $\frac12\Si_\infty^2-\frac14L^2\le5$ for all $p,q\ge629$.\footnote{The polynomial
and the root printed in \cite[\S7]{M20} are not those of the slope $\frac{10}{17}$; the values given here are, and
$2\times1.571886^2=4.9417$ agrees with the constant in the proof there.} Since the roots of $T_x+2$ depend continuously
on $(\alpha,\beta)$, \eqref{eq:upper} shows $\limsup_{p,q\to\infty}\Si_\infty(p,q)\le3.1438$. The expected value of the limit is
$\Si_\infty(\infty,\infty)=2|\zs|=3.1029$, and the certified lower bounds of Table~\ref{tab:eq} are consistent with this:
$3.127$, $3.112$, $3.103$, $3.099$ for $p=q=20,30,50,100$.

\subsection{Where the extremal ellipse touches (numerical)}
The statements of this subsection are numerical. They come from a best-first search of the Farey tree for the
cusp with the least value of $\Si$, with cusps computed by Newton's method from the recursion \eqref{eq:rec} to
$40$ digits and denominators up to about $10^9$. A search of this kind does not prove that a minimum is global.

\emph{Equal orders.} For $p=q\in\{3,4,5,6,7,12,\infty\}$ the minimum is at the limit of the cusps of the convergents of
$\sqrt2-1$ (and of $2-\sqrt2$, by symmetry), as Theorem~\ref{thm:D} proves for $p=\infty$. Successive cusps satisfy
$(z_{c_{k+1}}-z_{c_k})/\overline{(z_{c_k}-z_{c_{k-1}})}\to a$ with $|a|+|a|^{-1}=2\sqrt{5+\mu}$ to $30$ digits, as
Proposition~\ref{prop:fix} predicts ($|a|^2=\Lambda^{-1}$), and the half traces of the convergents at the limit point
converge to the coordinates of $P_\mu$. The values of $\Si$ at this point are in Table~\ref{tab:eq}. Along the extended
rays of the convergents the points with $W_{c_k}$ elliptic of order $n$ fall inside the extremal ellipse for $n=2$
when $p=\infty$ or $p=6$, for $n\le3$ when $p=4$, and at least for $n\le5$ when $p=3$; when the turnover
$S(p,p,n)$ is hyperbolic these points should be discrete groups, as in Proposition~\ref{prop:heck}. We expect
Theorems~\ref{thm:D} and~\ref{thm:E} to hold for all equal orders with $P_\mu$ in place of $P_0$, by the same three steps.

\emph{Unequal orders.} The slope at which the extremal ellipse touches is not always $\sqrt2-1$. Over all pairs
tried (Table~\ref{tab:slopes}) it lies between $0.3059$ and $0.4142$, after the reduction $x\mapsto1-x$. It equals
$\sqrt2-1$ for nearby orders which are not too small, such as $(5,6)$, $(6,7)$, $(6,8)$, $(7,8)$, $(7,12)$, $(8,12)$,
$(12,\infty)$, $(20,\infty)$; for $(3,4)$ and $(4,\infty)$ it is the golden slope $(3-\sqrt5)/2=[0;2,\overline1]$. If the first
order is fixed and the second is varied continuously in the recursion, the slope is a non-increasing step function
of the second order whose values are quadratic irrationals: for example, for first order $4$ the plateaux are
$0.414214$, $0.413397$, $0.413254$, $0.38673$, $0.386611$, $0.382767$, $0.381966$, reached at second orders up to
$4.4$, $4.7$, $5.2$, $6.2$, $7.1$, $13.3$ and beyond $16$. The explanation suggested by \S\ref{sec:heckoid} is that
at a boundary point whose slope has a periodic continued fraction the complement of the slice has a corner, so the
minimiser of $\Si$ stays there while the ellipses change, until their normal leaves the window of the corner. For
two parabolics at $\zs$ the window is $[-0.65^\circ,3.24^\circ]$. At $110$ digits no algebraic relation of small height
was found for the points of tangency for orders $(3,4)$, $(4,\infty)$, $(4,6)$, $(3,\infty)$.

\begin{table}[t]\centering\small
\begin{tabular}{clllccc}\toprule $(p,q)$ & slope & continued fraction & $\Si_\infty$ (num.) & $T$ & $\dinf$ (num.) & $\dinf\ge$\\\midrule
$(3,4)$ & 0.381966 & $[0;2,\overline{1}]$ & 3.66549 & 3.662 & 0.9592 & 0.9579\\
$(3,5)$ & 0.367218 & $[0;2,1,2,\overline{1,1,1,1,2}]$ & 3.55032 & 3.546 & 1.1544 & 1.1529\\
$(3,7)$ & 0.366026 & $[0;2,1,2,1,2,1,2,\dots]$ & 3.41383 & 3.410 & 1.4611 & 1.4598\\
$(3,12)$ & 0.305942 & $[0;3,3,1,2,1,1,1,1,\dots]$ & 3.29324 & 3.291 & 1.9751 & 1.9744\\
$(3,\infty)$ & 0.305941 & $[0;3,3,1,2,\overline{1,1,1,1,3,3}]$ & 3.21129 & 3.207 & -- & --\\
$(4,5)$ & 0.413254 & $[0;2,2,2,\overline{1}]$ & 3.51890 & 3.515 & 1.3818 & 1.3806\\
$(4,6)$ & 0.386730 & $[0;2,1,1,\overline{2}]$ & 3.46555 & 3.462 & 1.5449 & 1.5438\\
$(4,\infty)$ & 0.381966 & $[0;2,\overline{1}]$ & 3.29518 & 3.291 & -- & --\\
$(5,6)$ & 0.414214 & $[0;\overline{2}]$ & 3.40479 & 3.402 & 1.7253 & 1.7245\\
$(5,7)$ & 0.413397 & $[0;2,2,2,1,1,\overline{2}]$ & 3.37472 & 3.370 & 1.8659 & 1.8644\\
$(5,\infty)$ & 0.386730 & $[0;2,1,1,\overline{2}]$ & 3.27218 & 3.269 & -- & --\\
$(6,7)$ & 0.414214 & $[0;\overline{2}]$ & 3.32882 & 3.325 & 2.0202 & 2.0190\\
$(6,\infty)$ & 0.413393 & $[0;2,2,2,1,1,2,2,1,1,\dots]$ & 3.23524 & 3.231 & -- & --\\
$(7,\infty)$ & 0.414190 & $[0;2,2,2,2,2,1,1,2,\dots]$ & 3.20350 & 3.198 & -- & --\\
$(12,\infty)$ & 0.414214 & $[0;\overline{2}]$ & 3.13889 & 3.134 & -- & --\\
\bottomrule\end{tabular}
\caption{The point of tangency for some pairs of orders (numerical): its slope and continued fraction, the value
$\Si_\infty$ found, the certified lower bound $T$ of Table~\ref{tab:ne}, and the corresponding distances.}\label{tab:slopes}
\end{table}

\subsection{The spectral gap}
\begin{proof}[Proof of Corollary~\ref{cor:gap}]
By Theorem~\ref{thm:B}, $\dinf(p,q)\le\arccosh(4/L)$, and by Theorem~\ref{thm:delta1},
$\delta_1(p,q)=\arccosh(\Si_1/L)$ with $\Si_1=\Si_1(p,q)$. So the gap is at most
$\mathsf g(p,q)=\arccosh(4/L)-\arccosh(\Si_1/L)$. Now $\mathsf g$ is decreasing in $\Si_1$ and, for fixed $\Si_1<4$, increasing in $L$, since
$L\,\partial_L\mathsf g=\Si_1/\sqrt{\Si_1^2-L^2}-4/\sqrt{16-L^2}>0$. Among the pairs with $\Si_1=2$ the largest $L$ is at
$(3,6)$, where $\mathsf g=0.930$. For $q=3$, $p\ge7$ we have $\Si_1=2\cos\frac\pi p\ge2\cos\frac\pi7$ and $L\le L(3,7)$, so
$\mathsf g\le\mathsf g(3,7)=1.014$. For $q=p\ge7$, $\Si_1=2-L$ and
$L\,\partial_L\mathsf g=1/\sqrt{1-L}-4/\sqrt{16-L^2}>0$, so $\mathsf g(p,p)\le\mathsf g(9,9)=0.981$ for $p\ge9$, while $\mathsf g(7,7)=1.2636$ and $\mathsf g(8,8)=1.0803$. For these
two pairs we use \eqref{eq:upper} with the slope $\frac25$ instead: the five roots of $T_{2/5}+2$ have
$\Si\le3.44298$ for $(7,7)$ (roots $-0.34178\pm1.52660i$) and $\Si\le3.41416$ for $(8,8)$ (roots $-0.43559\pm1.52094i$),
which gives gaps of at most $1.1105$ and $0.9199$. The four
remaining pairs $(3,3)$, $(3,4)$, $(3,5)$, $(4,4)$ have $\mathsf g\le0.53$. For the lower bound at
$(7,7)$: $\dinf(7,7)\ge2.1559$ by Theorem~\ref{thm:T} and $\delta_1(7,7)=\arccosh\bigl(2\cos\frac{2\pi}7/\mu_7\bigr)=1.0905$,
so the gap there is at least $1.0654$, which exceeds the bound $1.014$ for every other pair.
Finally if $p\ne q$ are large, $\Si_1=2$ and $3\le\Si_\infty\le4$, so the gap is
$\arccosh(\Si_\infty/L)-\arccosh(2/L)=\log(\Si_\infty/2)+o(1)$.
\end{proof}

In \cite{M20} the largest gap found was $0.841$, at $(3,7)$; the pair $(7,7)$, where the gap is $1.066$
numerically, was overlooked there. If $\Si_\infty(p,q)\to2|\zs|$ as $p,q\to\infty$, as expected, then for $p\ne q$ the gap
tends to $\log|\zs|=0.4392$, the horoball distance at the extremal group for two parabolics.

\section{The computations}\label{sec:comp}

All programs are written in Python. The programs and the saved certificates were written with the Farey words
starting from $W_0=fg^{-1}$, so that a slope $x$ there is the slope $1-x$ of this paper; by the symmetry
$z\mapsto L-z$ (\S\ref{sec:prelim}) nothing else changes. The enclosures use the libraries \texttt{mpmath} (interval arithmetic) and IEEE
double arithmetic with outward rounding or explicit rounding margins.

\emph{Section~\ref{sec:lower}.} There are $120$ certificates. For every one a separate program rebuilds the bisection
from the saved boxes with exact comparisons of endpoints and confirms that the certified boxes and the boxes
discarded as outside the region tile the initial grid; the discarded boxes are rechecked with interval arithmetic.
The inequalities were confirmed by an independent interval method (plain recursion, no Taylor models) for two
certificates for two parabolics, and by independent code (traces from the letter-by-letter matrix product as exact
polynomials, $4000$ bit ball arithmetic) for $1634$ sampled boxes, the longest words included.
The remaining boxes, about $480\,000$, rest on one implementation. Point evaluations at $30$ digits at the
corners and at random points of $400$ boxes per certificate give ratios of the two sides of at most $0.995$.

\emph{Sections~\ref{sec:tracemap}--\ref{sec:minimum}.} The computations for Theorem~\ref{thm:cross}, Lemma~\ref{lem:roots} and
Theorems~\ref{thm:sign} and~\ref{thm:h1} take $18$ seconds for each parity and $8$ minutes for the cover. They were rerun independently
from the saved programs, and the cover of $\Omega$ was replayed in exact rational arithmetic: every node of the
bisection is certified, verified to be outside the region, or bisected with padded children covering the padded
parent. Sampled boxes were re-evaluated with separate code at $60$ to $90$ digits (largest ratio $|\phi|/|s|$ found:
$0.998$), and $600$ parameters at distances $10^{-33}$ to $3\times10^{-15}$ from $s_*$ were checked against
Lemma~\ref{lem:levels}. For small $k$ the points of the extended rays with $T_{c_k}=2$ were compared with the holonomy
of the two-bridge link complements computed by SnapPy (slopes $\frac25,\frac38,\frac5{12},\frac{12}{29},\frac{29}{70},\frac{41}{99}$;
agreement to $10^{-12}$), which is a check of the conventions and is not used.

\emph{Not checked.} The floating point model itself (the rounding margins are generous but rely on IEEE arithmetic);
and, by anyone other than the author of each piece, the hand proofs of Lemmas~\ref{lem:roots}, \ref{lem:scal}
and~\ref{lem:levels} in their present form. The programs and certificates are available from the author.

\paragraph{Acknowledgements.} Research supported in part by the New Zealand Marsden Fund. I thank Juan Souto for
explaining how the density theorem of \cite{NS} extends to the groups $\Z_p*\Z_q$.

\paragraph{Use of AI.} This paper was written with assistance from Claude Fable~5.2. In particular the method of \S\ref{sec:lower} and its certificates, the analysis of the trace map and the certificates of
\S\ref{sec:tracemap}--\S\ref{sec:minimum}, the numerical work of \S\ref{sec:orders}, Each part was read
critically by a separate session of the model before the author read it. The author has checked the arguments and
takes responsibility for the paper.

\end{document}